\documentclass[conference,letterpaper]{IEEEtran}
\usepackage[utf8]{inputenc}
\usepackage[T1]{fontenc}
\usepackage{url}
\usepackage{cite}
\usepackage[cmex10]{amsmath}
\usepackage{amssymb}
\usepackage{amsthm}
\usepackage{pgfplots,pgfplotstable}
\pgfplotsset{compat=1.18}
\usepackage[nospread,noshrink,nocheckfootnote,nocheckfloat]{flushend}
\AtEndDocument{\flushcolsend}
\newtheoremstyle{paper}
  {3pt}{3pt}{\normalfont\itshape}{0pt}
  {\normalfont\bfseries}{.}{0.5em}{}
\theoremstyle{paper}
\newtheorem{theorem}{Theorem}
\newtheorem{lemma}{Lemma}
\newtheorem{conjecture}{Conjecture}
\newtheoremstyle{paperremark}
  {3pt}{3pt}{\normalfont}{0pt}
  {\normalfont\bfseries}{.}{0.5em}{}
\theoremstyle{paperremark}
\newtheorem{remark}{Remark}
\newtheorem{definition}{Definition}
\theoremstyle{paper}
\DeclareMathOperator{\supp}{\mathsf{supp}}
\DeclareMathOperator{\atanh}{\mathsf{arctanh}}
\newcommand{\X}{\mathcal X}
\newcommand{\Y}{\mathcal Y}
\newcommand{\E}{\mathbb E}
\DeclareSymbolFont{sansGreek}{OML}{cmbrm}{m}{it}
\DeclareMathSymbol{\sansrho}{\mathord}{sansGreek}{"1A}
\newcommand{\Div}[1]{\mathsf{D}_{\let\rho\sansrho\mathsf{#1}}}
\newcommand{\Jdiv}[1]{\Div{#1}^{\mathsf{J}}}
\newcommand{\etaJ}{\eta^{\mathrm J}}

\begin{document}
\title{On Strong Data Processing Coefficients for Jeffreys-R\'enyi Divergences}
\author{%
  \IEEEauthorblockN{Anuj Kumar Yadav}
  \IEEEauthorblockA{School of Computer and Communication Sciences\\
                    École Polytechnique Fédérale de Lausanne (EPFL)\\
                    Lausanne, Switzerland\\
                    Email: anuj.yadav@epfl.ch}
}

\maketitle

\begin{abstract}
We study strong data processing inequality (SDPI) coefficients for Jeffreys-R\'enyi divergences, i.e., symmetrized Rényi divergences, associated with channels between finite alphabets. For every finite positive order, we show that the defining supremum can be restricted to pairs of input distributions with a common support of two symbols. We establish that the coefficient is non-decreasing in the order and equals the chi-squared coefficient for orders up to one. For orders above one, the binary reduction follows from a product inequality that controls the two directional
power sums simultaneously. We then apply these results to $q$-ary symmetric channels with positive, unequal diagonal and off-diagonal transition probabilities. For $q=2$, the coefficient equals its order-one value up to $\rho_\star=(1+\sqrt{3})/2$ and strictly exceeds this value at every higher finite order. For $q\geq 3$, we give an explicit threshold $\rho_c<\rho_\star$ above which the coefficient strictly exceeds its order-one value, and our numerical results suggest that this threshold is exact.
\end{abstract}

\section{Introduction}\label{sec:intro}
Consider a discrete channel $W=W_{Y|X}:\X\to\Y$ between finite alphabets.
For two input probability mass functions (PMFs) $P_0,\,P_1\in\Delta(\X)$, let $Q_0,\,Q_1\in\Delta(\Y)$ denote the corresponding output PMFs, where $\Delta(\X)$ denotes the probability simplex on $\X$.~Thus, $Q_i=P_i\cdot W$, or equivalently,
\begin{equation}
 Q_i(y)=\sum_{x\in\X}P_i(x)W_{Y|X}(y|x), 
 \label{eq:channel}
\end{equation}
for $i\in\{0,1\}$.~The data processing inequality (DPI) is a fundamental result in information theory and statistics, which states that processing  observations cannot increase the statistical distinguishability between their distributions.~For a divergence $\mathsf{D}$ that is monotone under stochastic transformations, we have the following
\[
 \mathsf{D}(Q_0,Q_1)\leq \mathsf{D}(P_0,P_1).
\]
The DPI holds, in particular, for Kullback-Leibler (KL) divergence~\cite{cover-thomas}, $f$-divergences~\cite{polyanskiy2017}, and R\'enyi divergences~\cite{vanerven2014}.~For a fixed channel $W$, the strong data processing inequality (SDPI) strengthens this bound by quantifying the contraction of the divergence i.e.,
\[
 \mathsf{D}(Q_0,Q_1)\leq \eta_{\mathsf{D}}(W)\,\mathsf{D}(P_0,P_1).
\]
The SDPI coefficient, also known as the contraction coefficient, $\eta_{\mathsf{D}}(W)\in[0,1]$ is the smallest constant for which this inequality holds for every input pair $(P_0,P_1)$ with $0<\mathsf{D}(P_0,P_1)<\infty$~\cite{polyanskiy2017}.~Equivalently, it is the supremum of the fraction of input divergence retained at the output.~If each processing step has coefficient at most $c<1$, then $k$ steps contract the divergence by a factor at most $c^k$.~Such bounds allow us to control information transmission through noisy networks~\cite{polyanskiy2017}, and quantify the rate at which Markov chains converge to stationarity~\cite{raginsky2016}.~The SDPI coefficients are also widely used to derive minimax lower bounds on estimation error under communication~\cite{xu2017} and local privacy constraints~\cite{duchi2018}.

In this paper, we study the contraction of Jeffreys-R\'enyi divergences for positive orders.~For $\rho>0$, $\rho\neq1$, the R\'enyi divergence is defined as
\begin{equation}
 \Div{\rho}(P_0\|P_1)
 =\frac{1}{\rho-1}\log\sum_{x\in\X} P_0(x)^\rho P_1(x)^{1-\rho}.
 \label{eq:renyi}
\end{equation}
At $\rho=1$, $\Div{1}$ is defined by continuity and equals the well-known KL divergence.~The Jeffreys-R\'enyi divergence, which treats the two
input PMFs symmetrically, is defined as
\begin{equation}
 \Jdiv{\rho}(P_0,P_1)
 =\Div{\rho}(P_0\|P_1)+\Div{\rho}(P_1\|P_0).
 \label{eq:jeffreys}
\end{equation}
At order infinity, it coincides with Hilbert's projective metric~\cite{hilbert1895,birkhoff1957}.~Gohari et al.~\cite{gohari2020} used Jeffreys-Rényi divergences to define a dependence measure whose order-infinity value gives a condition for zero secret-key capacity in an erasure model.~Salazar~\cite{salazar2024} used Jeffreys-Rényi divergences to bound observable fluctuations in the classical form of generalized thermodynamic uncertainty relations.~The order-infinity divergence also gives the sensitivity of log-likelihood-ratio scores with respect to neighboring datasets that differ in one observation, as used in differentially private change-point detection~\cite{zhang2021,yadav2026}.

As a consequence of the additivity of R\'enyi divergence over independent products~\cite[Thm.~28]{vanerven2014}, for every $0<\rho<\infty$, we also have
\[
 \Jdiv{\rho}(P_0,P_1)
 =\Div{\rho}(P_0\otimes P_1\|P_1\otimes P_0).
\]
Passing each coordinate independently through $W$ induces the output PMFs $Q_0\otimes Q_1$ and $Q_1\otimes Q_0$. Applying the R\'enyi DPI to the product channel $W\otimes W$
therefore gives the DPI for Jeffreys-R\'enyi divergence.~For a fixed channel $W$, the SDPI coefficient for Jeffreys-Rényi divergence of order $\rho$ is
\begin{equation}
 \etaJ_\rho(W)
 =\sup_{\substack{P_0,P_1\in\Delta(\X)\\
                  0<\Jdiv{\rho}(P_0,P_1)<\infty}}
      \frac{\Jdiv{\rho}(Q_0,Q_1)}{\Jdiv{\rho}(P_0,P_1)}.
 \label{eq:coefficient}
\end{equation}
At order infinity, this coefficient has been used to quantify the cost of local differential privacy in parametric change-point localization~\cite{yadav2026}.

\subsection{Related Work}
Ahlswede and G\'acs~\cite{ahlswede1976} showed that the SDPI coefficients for KL and chi-squared divergences coincide when both input PMFs are optimized (see also~\cite[Thm.~3]{polyanskiy2017}). Choi, Ruskai, and Seneta~\cite{choi1994} established the corresponding equality for non-affine operator-convex $f$-divergences. Raginsky~\cite{raginsky2016} studied SDPI coefficients and their relation to $\Phi$-Sobolev inequalities for discrete channels. Ordentlich and Polyanskiy~\cite{ordentlich2022} proved that the SDPI coefficient of any $f$-divergence can be approached by binary input PMFs supported on a common pair of symbols. Makur and Polyanskiy~\cite{makur2018} obtained bounds on the KL SDPI coefficients of $q$-ary symmetric channels. Gu and Polyanskiy~\cite{gu2023} subsequently computed these coefficients exactly.
\smallbreak
Let $\eta_\rho(W)$ denote the SDPI coefficient for the directional R\'enyi divergence $\Div{\rho}$.~For $\rho>1$, Jin et al.~\cite{jin2024} proved the lower bound $\eta_\rho(W)\geq\eta_{\chi^2}(W)$, where $\eta_{\chi^2}(W)$ is the chi-squared SDPI coefficient.~At order infinity, Yadav et al.~\cite[Thms.~D.1 and~D.3]{yadav2026} established binary reduction for the directional R\'enyi SDPI coefficient and computed its exact value for $q$-ary symmetric channels. Concurrently, Vandenbroucque et al.~\cite[Thms.~1 and~5]{vandenbroucque2026early} established binary reduction for all orders $\rho\in[1,\infty]$
and obtained an exact order-infinity formula for arbitrary finite alphabet channels.~In a subsequent work~\cite{vandenbroucque2026}, the authors extended the binary reduction to every order $\rho>0$ and established that $\eta_\rho(W)=\eta_{\chi^2}(W)$ for $\rho\in(0,1]$. They also showed that $\eta_\rho(W)$ is non-decreasing on $(0,\infty]$. For the symmetric sum, adding the two directional SDPIs only gives $\etaJ_\rho(W)\leq\eta_\rho(W)$ for every order $\rho$.
\smallbreak
For Jeffreys-R\'enyi divergence, the order-infinity SDPI coefficient is also the Birkhoff's contraction coefficient for Hilbert's projective metric.~In~\cite[Thm.~4.2]{yadav2026}, the authors provided a direct proof for binary reduction in the context of locally private change-point detection.~However, the binary reduction at this order also follows from Birkhoff's contraction formula~\cite{birkhoff1957}.

\subsection{Our Contributions}
We establish the following results for Jeffreys-R\'enyi SDPI coefficients:
\begin{itemize}

\item \textbf{Binary input distributions.}
For every finite channel $W$  and order $\rho \in (0,\infty)$, we prove that the supremum defining $\etaJ_\rho(W)$ can be restricted to input PMFs with a common support of two symbols (Thm.~\ref{thm:binary}).~For $\rho\in(0,1]$, we show that $\etaJ_\rho(W)=\eta_{\chi^2}(W)$, which also equals
$\eta_{\rho}(W)$ by~\cite{vandenbroucque2026}. This
common value is approached by pairs of binary input PMFs that converge to one another.~For $\rho>1$, we establish a product inequality on the simplex (Lemma~\ref{lem:product}) and apply it to the two directional power sums, which yields the binary reduction.
\smallbreak
\item \textbf{Monotonicity in the order.}
We show that for every finite channel $W$,  the Jeffreys-Rényi SDPI coefficient is non-decreasing in the order $\rho$ i.e., $\etaJ_\alpha(W)\leq\etaJ_\beta(W)$ for every
$0<\alpha\leq\beta\leq\infty$ (Thm.~\ref{thm:order}).
\smallbreak
\item \textbf{$q$-ary symmetric channels.}
Let $W$ be a $q$-ary symmetric channel with diagonal entries $v$ and off-diagonal entries $u$, where $u\neq v$ and $u,\,v>0$. For $0<\rho\leq 1$, we show that $\eta^{\mathrm{J}}_{\rho}(W)=(v-u)^2/(v+u)$, which is the KL SDPI coefficient computed in~\cite{gu2023}. For $1<\rho<\infty$, we have
\begin{equation*}
  \eta^{\mathrm{J}}_{1}(W)\le \eta^{\mathrm{J}}_{\rho}(W) < \frac{|v-u|}{v+u}.
\end{equation*}
For $q=2$, the Jeffreys-Rényi SDPI coefficient equals its order-one value for
$\rho\leq\rho_\star=(1+\sqrt{3})/2$ and exceeds it at every finite
$\rho>\rho_\star$. For $q\geq 3$, it exceeds its order-one value at every finite order above an explicit threshold $\rho_{\mathrm{c}}<\rho_\star$ (Thm.~\ref{thm:symmetric}). Our numerical results suggest that this threshold is exact (Conj.~\ref{conj:q-threshold}).
\end{itemize}

\subsection{Notation and Preliminaries}\label{sec:notation}
Throughout the paper, we assume that $2\leq|\X|<\infty$ and $1\leq|\Y|<\infty$. All logarithms are to the natural base, unless stated otherwise. We use $\Delta(\mathcal S)$ to denote the set of PMFs on the set $\mathcal S$.  The support of a PMF $P$ is defined as $\supp(P)=\{x:P(x)>0\}$. Further, we use $P\ll Q$ to denote that $P$ is absolutely continuous with respect to $Q$, equivalently, $\supp(P)\subseteq\supp(Q)$. Common zero terms are omitted from divergence sums.
\smallbreak
The supremum in~\eqref{eq:coefficient} is over all input pairs with positive and finite input divergence. For $0<\rho<1$, a zero in either PMF gives a zero summand in~\eqref{eq:renyi}, so $\Jdiv{\rho}(P_0,P_1)$ is finite exactly when the supports overlap. For $1\leq\rho\leq\infty$, $\Div{\rho}(P_0\|P_1)$ is finite  iff $P_0\ll P_1$, so the symmetric sum is finite when the supports
agree i.e., $\supp(P_0)=\supp(P_1)$~\cite{vanerven2014}.
\smallbreak
When $P_0$ and $P_1$ have common support $\mathcal S$, their likelihood ratio is taken on $\mathcal S$. Their output PMFs have common support $\{y:W(y|x)>0\text{ for some }x\in\mathcal S\}$. We define $\Jdiv{\infty}(P_0,P_1)=\lim_{\rho\to\infty}\Jdiv{\rho}(P_0,P_1)$ and $\etaJ_\infty(W)$ by the
same supremum in~\eqref{eq:coefficient}.

\section{Main Results}\label{sec:general}
\subsection{A product inequality on the simplex}
\smallbreak
First, we establish a product inequality on the simplex, which is the main ingredient in our proof for the binary reduction for Jeffreys-Rényi SDPI coefficient for $\rho>1$. The inequality can also be derived from a result of Carrizosa and Plastria on biobjective quasiconvex maximization~\cite{carrizosa2000dominators}. We provide a different, short, and self-contained proof.

\begin{lemma}\label{lem:product}
Let $\mathcal S$ be a finite and non-empty set. Let $F_1, F_2, G_1, G_2 :\Delta(\mathcal S) \to (0,\infty)$ be such that $F_1$ and $F_2$ are convex functions while $G_1$ and $G_2$ are concave functions. If
\[F_1(z)F_2(z)\leq G_1(z)G_2(z)\]
at every point $z \in \Delta(\mathcal S)$ with at most two positive coordinates (i.e., $z$ is a vertex or lies on an edge of the simplex), then we have that $F_1(z)F_2(z)\leq G_1(z)G_2(z)$, for every point $z \in \Delta(\mathcal S)$.
\end{lemma}

\begin{proof}
We will prove our result by contradiction. Let us assume that
$F_1(z_0)F_2(z_0)>G_1(z_0)G_2(z_0)$ for some $z_0\in\Delta(\mathcal{S})$.
On the face spanned by the support of $z_0$, let $\tau=F_1(z_0)/G_1(z_0)$. We observe that the function $F_1-\tau G_1$ is convex and vanishes at $z_0$. Since $z_0$ is in the relative interior of this face, the function has an affine minorant $\ell$ on the face such that $\ell(z_0)=0$~\cite[Thm.~23.4]{rockafellar1970}.
\begin{figure}[h]
\centering
\begingroup
\definecolor{simplexedge}{RGB}{29,73,126}
\definecolor{simplexblue}{RGB}{34,96,174}
\definecolor{simplexpoint}{RGB}{220,80,22}
\definecolor{simplexgray}{RGB}{88,88,88}
\definecolor{simplexfill}{RGB}{245,247,250}
\begin{tikzpicture}[
  x=0.98cm,y=0.98cm,
  font=\fontsize{9.5}{11}\selectfont,
  line cap=round,line join=round,
  every node/.style={inner sep=1.5pt}
]
\coordinate (a) at (0,0);
\coordinate (b) at (3.26,0);
\coordinate (c) at (1.63,2.82);
\coordinate (vone) at (0.3586,0.6204);
\coordinate (vtwo) at (2.5265,1.269);
\coordinate (z) at (1.334155,0.91227);

\fill[simplexfill] (a)--(b)--(c)--cycle;
\draw[simplexedge,line width=0.8pt] (a)--(b)--(c)--cycle;
\draw[simplexblue,line width=1.15pt] (vone)--(vtwo);

\foreach \point in {a,b,c}
  \fill[simplexedge] (\point) circle[radius=0.95pt];
\draw[simplexblue,fill=white,line width=0.9pt]
  (vone) circle[radius=2.15pt];
\fill[simplexblue] (vtwo) circle[radius=2.4pt];
\fill[simplexpoint] (z) circle[radius=2.1pt];

\node[below=4pt] at (a) {$(1,0,0)$};
\node[below=4pt] at (b) {$(0,1,0)$};
\node[above=4pt] at (c) {$(0,0,1)$};
\node[text=simplexblue,left=5pt] at (vone) {$v_1$};
\node[text=simplexblue,right=4pt] at (vtwo) {$v_2$};
\node[text=simplexpoint,above=5pt] at (z) {$z_0$};
\node[text=simplexblue] at (1.80,1.40) {$C$};
\node[text=simplexgray,rotate=16.656] at (1.62,0.50)
  {$F_1\geq\tau G_1$};

\coordinate (hone) at (4.81,0.02);
\coordinate (htwo) at (7.94,2.12);
\coordinate (hz) at (6.2185,0.69275);
\draw[simplexgray,line width=0.6pt] (4.81,0.47)--(7.94,0.47);
\draw[simplexgray,line width=0.5pt,densely dotted]
  (4.81,0.47)--(hone);
\draw[simplexgray,line width=0.5pt,densely dotted]
  (7.94,0.47)--(htwo);
\draw[simplexgray,line width=0.5pt,densely dotted]
  (6.2185,0.47)--(hz);
\draw[simplexgray,line width=0.65pt,dash pattern=on 3.5pt off 3pt]
  (hone)--(htwo);
\draw[simplexpoint,line width=1.15pt]
  plot[domain=0:1,samples=70,variable=\t]
  ({4.81+3.13*\t},{0.02+\t+1.1*\t*\t});
\draw[simplexblue,fill=white,line width=0.9pt]
  (hone) circle[radius=2.15pt];
\fill[simplexblue] (htwo) circle[radius=2.4pt];
\fill[simplexpoint] (hz) circle[radius=2.1pt];

\node[text=simplexgray] at (5.46,2.25) {along $C$};
\node[text=simplexpoint] at (5.62,1.94) {$F_2-G_2/\tau$};
\node[text=simplexgray,left=5pt] at (4.81,0.47) {$0$};
\node[text=simplexblue,below=4pt] at (hone) {$v_1$};
\node[text=simplexblue,below=4pt] at (7.94,0.47) {$v_2$};
\node[text=simplexpoint,below=4pt] at (6.2185,0.47) {$z_0$};
\end{tikzpicture}
\endgroup
\caption{Illustration of the proof of Lemma~\ref{lem:product} on the simplex
$\Delta(\{1,2,3\})$. Suppose $F_1F_2>G_1G_2$ at $z_0$ and let $\tau=F_1(z_0)/G_1(z_0)$.~\textbf{Left:} The figure shows the segment $C=[v_1,v_2]$ through $z_0$ on which the affine minorant $\ell$ vanishes. Since $\ell\le F_1-\tau G_1$, we have $F_1\ge\tau G_1$ throughout $C$.~\textbf{Right:} The figure shows $H=F_2-G_2/\tau$ along this segment. By convexity, the graph of $H$ lies on or below the dashed chord joining its endpoints. Since $H(z_0)>0$, at least one endpoint value must be positive. Here $H(v_2)>0$, so the product inequality
also fails at $v_2$, on an edge of the simplex.}
\label{fig:product-simplex}
\end{figure}
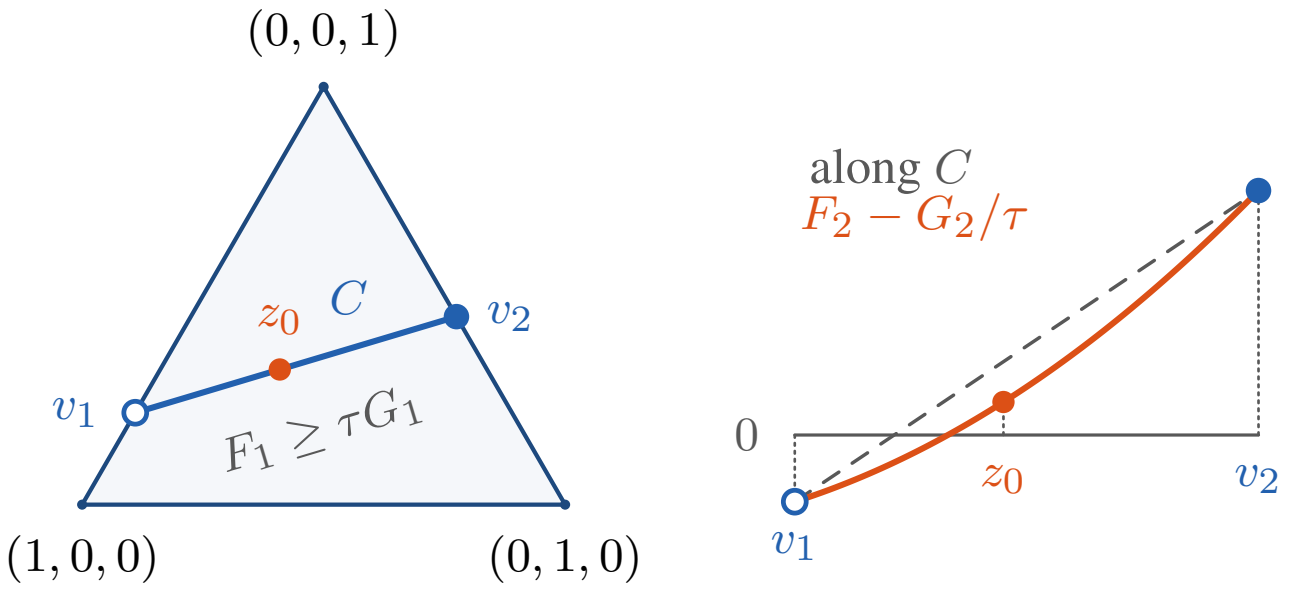
Let $C$ be the intersection of the face with $\{\ell=0\}$. If $\ell$ is constant, then $C$ is the whole face itself. In both cases, we have $F_1\ge\tau G_1$ everywhere on $C$, since $F_1-\tau G_1\ge\ell=0$ there. Moreover, $F_2-G_2/\tau$ is convex and strictly positive at $z_0$. Since $C$ is a non-empty polytope and $z_0\in C$, $z_0$ is a convex combination of its vertices. By convexity of $F_2-G_2/\tau$, at least one vertex $v$ satisfies $F_2(v)>G_2(v)/\tau$.

Now, let us assume that $v$ has three or more positive coordinates. Then, there is a non-zero perturbation on these coordinates that preserves their sum and the affine equation $\ell=0$. Small perturbations of $v$ in both directions belong to $C$, contradicting the fact that $v$ is a vertex. Thus, $v$ has at most two positive coordinates. Consequently, we obtain
\begin{equation*}
  F_1(v)F_2(v)\ge\tau G_1(v)F_2(v)>G_1(v)G_2(v),
\end{equation*}
where we used strict positivity of the factors. This contradicts the hypothesis of the lemma and thus proves our result. In Fig.~\ref{fig:product-simplex}, we illustrate the reduction to edges. This completes our proof.
\end{proof}
It is important to note that the products $F_1F_2$ and $G_1G_2$ need not be convex and concave, respectively, so the conclusion does not follow from a direct convexity argument. In the proof of Thm.~\ref{thm:binary} for $\rho>1$, $F_1$ and
$F_2$ are the two output power sums before normalization, $G_1$ and $G_2$
are constructed from the corresponding input power sums, and points with at most
two positive coordinates correspond to pairs of input PMFs with a common
support of size at most two. 

\subsection{Binary reduction}

We show that for every finite positive order, the supremum in~\eqref{eq:coefficient} can be restricted to input PMFs supported on a common pair of symbols.
\begin{theorem}\label{thm:binary}
Let $W:\X\to\Y$ be a channel between finite alphabets with $|\X|\geq2$, and fix $\rho \in (0,\infty)$. For $P_0,\,P_1\in\Delta(\X)$, let $Q_i=P_i\cdot W$, for $i\in\{0,1\}$. The SDPI coefficient of $W$ for Jeffreys-R\'enyi divergence of order $\rho$ is approached by binary input distributions. More specifically,
\begin{equation}
 \etaJ_\rho(W)
 =\sup_{\substack{P_0,P_1\in\Delta(\X)\\
           0<\Jdiv{\rho}(P_0,P_1)<\infty\\
           \supp(P_0)=\supp(P_1)\\
           |\supp(P_0)|\leq2}}
       \frac{\Jdiv{\rho}(Q_0,Q_1)}{\Jdiv{\rho}(P_0,P_1)}.
 \label{eq:binary-sup}
\end{equation} 
Furthermore, for
$0<\rho\leq1$, we have that
\begin{equation}
 \etaJ_\rho(W)=\eta_{\chi^2}(W)=\eta_\rho(W),
 \label{eq:chi-equality}
\end{equation}
where $\eta_{\chi^2}(W)$ and $\eta_\rho(W)$ denote the SDPI coefficients for
chi-squared divergence and directional Rényi divergence, respectively.
\end{theorem}
\begin{proof}[Proof sketch]
For $0<\rho\leq1$, we first note that each directional R\'enyi divergence contracts by at most $\eta_{\chi^2}(W)$, by the Hellinger argument in~\cite[proof of Thm.~8]{vandenbroucque2026} for $\rho<1$ and the KL SDPI~\cite{ahlswede1976} at $\rho=1$.
Adding the two directional inequalities gives the same upper bound for Jeffreys-R\'enyi divergence. A local perturbation of a binary pair that is nearly extremal for $\chi^2$~\cite[Thm.~2]{ordentlich2022} shows that binary pairs approach this bound. For $\rho>1$, the directional reduction in~\cite[App.~B-J]{vandenbroucque2026} fixes the likelihood ratio and uses the fact that the output power sum is convex and the input power sum is linear in the reference PMF. For Jeffreys-R\'enyi divergence, the SDPI involves a product of two power sums. Bounding each factor by convexity produces cross terms from different binary pairs, whereas the binary SDPI only bounds products from the same pair. We introduce a normalizing factor so that the reference PMF can vary over the simplex on
the common input support. Lemma~\ref{lem:product} then reduces the resulting product
inequality to the edges of the simplex, which correspond to binary input pairs. The detailed proof appears in Appendix~\ref{sec:finite}.
\end{proof}

\begin{remark}\label{rem:binary-consequences}
Thm.~\ref{thm:binary} shows that the SDPI coefficient can be approached by input PMFs supported on a common pair of symbols. This reduces a $2(|\X|-1)$-dimensional optimization to a two-dimensional search for each of the $\binom{|\X|}{2}$ possible
supports. The supremum may be approached by PMFs that converge to one another.
\end{remark}

\subsection{Order Monotonicity}
\smallbreak
\begin{remark}
For fixed input PMFs, we know that $\Jdiv{\rho}$ is non-decreasing in $\rho$ by the corresponding property of the directional Rényi divergences and addition~\cite[Thm.~3]{vanerven2014}. Therefore, both the numerator and denominator in~\eqref{eq:coefficient} are non-decreasing in the order $\rho$. However, we should note that this does not necessarily imply the monotonicity of the Jeffreys-Rényi SDPI coefficient. Moroever, the ratio in Jeffreys-R\'enyi SDPI coefficient is a weighted average of the two directional ratios, with reference PMFs $P_1$ and $P_0$, and the weights also depend on $\rho$. In particular, for $1<\alpha<\beta$, the directional monotonicity in~\cite[Cor.~2(a)]{vandenbroucque2026} only gives the common upper bound $\eta_{\beta}(W)$ on $\eta^{\mathrm{J}}_{\alpha}(W)$ and $\eta^{\mathrm{J}}_{\beta}(W)$.
\end{remark}
\smallbreak
Nevertheless, in the next theorem, we show that the Jeffreys-R\'enyi SDPI
coefficient is non-decreasing in the order $\rho>0$.

\begin{theorem}[Monotonicity in the order]\label{thm:order}
For every finite alphabet channel $W$ and all $0<\alpha\leq\beta\leq \infty$, the Jeffreys-R\'enyi SDPI coefficients satisfy
\[
 \etaJ_\alpha(W)\leq\etaJ_\beta(W).
\]
\end{theorem}
\smallbreak
\begin{proof}[Proof sketch]
We will prove our result in three cases. For $0<\alpha\leq1$ and finite $\beta$,~\eqref{eq:chi-equality} and the lower bound in the proof of Thm.~\ref{thm:binary} (Appendix~\ref{sec:finite}) give $\etaJ_\alpha(W)=\eta_{\chi^2}(W)\leq\etaJ_\beta(W)$.

For the case when $1<\alpha<\beta<\infty$, set $\kappa=\etaJ_\beta(W)$
and use Thm.~\ref{thm:binary} to reduce to binary input PMFs. Let $L>0$ be the difference between their two input log-likelihood ratios.~\eqref{eq:order-product} expresses $(\rho-1)\Jdiv{\rho}$ at the input and output as functions of
$\xi_\rho=\cosh((\rho-\tfrac12)L)$. Both functions vanish at order one. Since the input function has a positive derivative with respect to $\xi$, we can consider the ratio of the output derivative to the input derivative, which at order one is at
most $\eta^{\mathrm{J}}_{1}(W)\le\kappa$. Lemma~\ref{lem:order-convex} shows that the orders $\rho\geq1$ at which this derivative ratio is at most $\kappa$ form an
interval containing one. Hence, the output function minus $\kappa$ times the input function is non-increasing on this interval and non-decreasing after it, so its
maximum over $1\le\rho\le\beta$ is attained at an endpoint. It is zero at order one and nonpositive at order $\beta$, which proves our result for this case.

Finally, for $\beta=\infty$, the same derivative ratio tends to the order-infinity divergence ratio. For binary inputs, we show that the derivative ratio at order one is also bounded by this limit. Both endpoint values are at most $\etaJ_\infty(W)$, so the convexity in Lemma~\ref{lem:order-convex} gives the derivative bound at every
finite order above one, and hence $\eta^{\mathrm{J}}_{\alpha}(W) \leq \eta^{\mathrm{J}}_{\infty}(W)$ for every $1 < \alpha < \infty$. The case $0<\alpha\leq1$ then follows by comparison through order two. The detailed proof appears in Appendix~\ref{app:order}.
\end{proof}

\section{$q$-ary Symmetric Channels}\label{sec:symmetric}
We now apply Thms.~\ref{thm:binary} and~\ref{thm:order} to analyze the values of Jeffreys-Rényi SDPI coefficients for $q$-ary symmetric channels.
\begin{definition}[$q$-ary symmetric channel]\label{def:qary-symmetric}
Let $\X=\Y=\{1,\ldots,q\}$, where $q\geq2$. A channel $W=W_{Y|X}:\X\to\Y$ is said to be $q$-ary symmetric if, for some $u,v\in[0,1]$, we have
\[
 W_{Y|X}(y|x)=v\cdot\mathbf{1}\{y=x\}
             +u\cdot\mathbf{1}\{y\ne x\},
\]
for all $x\in\X$ and $y\in\Y$, where $v=1-(q-1)u$.
\end{definition}
By Thm.~\ref{thm:binary} and symmetry, it suffices to consider input PMFs supported on a fixed pair of input symbols. For $q>2$, the output may lie outside this pair. We show that these additional outputs affect the range of orders for which the coefficient is equal to its order-one value.

\begin{theorem}[$q$-ary symmetric channels]\label{thm:symmetric}
Let $W$ be a $q$-ary symmetric channel with $u,v>0$ and
$u\ne v$. Let $\rho_\star=(1+\sqrt{3})/2$ and define
\begin{equation}
 \rho_c(W)=\frac12\left(1+
 \sqrt{1+\frac{16v}{8v+3(q-2)(v-u)^2}}\right).
 \label{eq:rhoc}
\end{equation}
Then,
\begin{enumerate}
\item[(a)] We have that $\eta_{\chi^2}(W)=(v-u)^2/(v+u)$~\cite{gu2023}. Moreover, $\eta^{\mathrm{J}}_{\rho}(W)=\eta_{\chi^2}(W)$ for every
$0<\rho\leq 1$, and $\eta^{\mathrm{J}}_{\infty}(W)=|v-u|/(v+u)$. Further, for every $1<\rho<\infty$, we have
\begin{equation}\label{eq:qary-bounds}
  \frac{(v-u)^2}{v+u}\leq\eta^{\mathrm{J}}_{\rho}(W)<\frac{|v-u|}{v+u}.
\end{equation}
\item[(b)] For every finite $\rho>\rho_c(W)$,
$\etaJ_\rho(W)>\eta_{\chi^2}(W)$.
\item[(c)] If $q=2$, then $\rho_c(W)=\rho_\star$, and for every
$0<\rho<\infty$,
\[
 \etaJ_\rho(W)=\eta_{\chi^2}(W)
 \quad\Longleftrightarrow\quad \rho\leq\rho_\star.
\]
\end{enumerate}
\end{theorem}
\begin{proof}
The proof appears in Appendix~\ref{app:symmetric}.
\end{proof}
For $q\geq 3$, we have $3(q-2)(v-u)^2>0$, so the fraction in~\eqref{eq:rhoc} is smaller than $2$ and $\rho_c(W)<\rho_\star$. Hence, part (b) gives strict inequality on $(\rho_c(W),\rho_\star]$. In particular, the equality at $\rho_\star$ in part (c) holds only when $q=2$. By Thm.~\ref{thm:order}, the positive orders at which $\etaJ_\rho(W)=\eta_{\chi^2}(W)$ form an initial interval. For $q=2$, its endpoint is $\rho_\star$. For $q\geq3$, it is at most $\rho_c(W)$. We conjecture that the latter bound is exact.

\begin{conjecture}\label{conj:q-threshold}
Let $W$ satisfy the assumptions of Thm.~\ref{thm:symmetric},
with $q\geq3$. For every $0<\rho<\infty$,
\[
 \etaJ_\rho(W)=\frac{(v-u)^2}{v+u}
 \quad\Longleftrightarrow\quad
 \rho\leq\rho_c(W).
\]
\end{conjecture}

\section{Numerical Illustrations}\label{sec:numerical}

\begin{figure}[!t]
\centering
\begingroup
\providecommand{\figureaxiswidth}{6.6cm}
\providecommand{\figureaxisheight}{5.94cm}
\ifdefined\hypersetup\hypersetup{hidelinks}\fi
\definecolor{upperblue}{RGB}{0,0,255}
\definecolor{uppermagenta}{RGB}{153,0,153}
\definecolor{uppergreen}{RGB}{0,140,0}
\definecolor{upperred}{RGB}{255,0,0}
\pgfplotstableread{
rho chi renyi jeffreys
0.05 0.4272406549544 0.4272406549544 0.4272406549544
0.1 0.4272406549544 0.4272406549544 0.4272406549544
0.15 0.4272406549544 0.4272406549544 0.4272406549544
0.2 0.4272406549544 0.4272406549544 0.4272406549544
0.25 0.4272406549544 0.4272406549544 0.4272406549544
0.3 0.4272406549544 0.4272406549544 0.4272406549544
0.35 0.4272406549544 0.4272406549544 0.4272406549544
0.4 0.4272406549544 0.4272406549544 0.4272406549544
0.45 0.4272406549544 0.4272406549544 0.4272406549544
0.5 0.4272406549544 0.4272406549544 0.4272406549544
0.55 0.4272406549544 0.4272406549544 0.4272406549544
0.6 0.4272406549544 0.4272406549544 0.4272406549544
0.65 0.4272406549544 0.4272406549544 0.4272406549544
0.7 0.4272406549544 0.4272406549544 0.4272406549544
0.75 0.4272406549544 0.4272406549544 0.4272406549544
0.8 0.4272406549544 0.4272406549544 0.4272406549544
0.85 0.4272406549544 0.4272406549544 0.4272406549544
0.9 0.4272406549544 0.4272406549544 0.4272406549544
0.95 0.4272406549544 0.4272406549544 0.4272406549544
1 0.4272406549544 0.4272406549544 0.4272406549544
1.01 0.4272406549544 0.4272406549544 0.4272406549544
1.02 0.4272406549544 0.4272406549544 0.4272406549544
1.03 0.4272406549544 0.4272406549544 0.4272406549544
1.04 0.4272406549544 0.4272406549544 0.4272406549544
1.05 0.4272406549544 0.4272406549544 0.4272406549544
1.06 0.4272406549544 0.4272406549544 0.4272406549544
1.07 0.4272406549544 0.4272406549544 0.4272406549544
1.08 0.4272406549544 0.4272406549544 0.4272406549544
1.09 0.4272406549544 0.4272406549544 0.4272406549544
1.1 0.4272406549544 0.4272406549544 0.4272406549544
1.11 0.4272406549544 0.4272406549544 0.4272406549544
1.12 0.4272406549544 0.4272406549544 0.4272406549544
1.13 0.4272406549544 0.4272406549544 0.4272406549544
1.14 0.4272406549544 0.4272990043732 0.4272406549544
1.15 0.4272406549544 0.4275687592486 0.4272406549544
1.16 0.4272406549544 0.428032622614 0.4272406549544
1.17 0.4272406549544 0.428666475308 0.4272406549544
1.18 0.4272406549544 0.4294496144566 0.4272406549544
1.19 0.4272406549544 0.4303641277545 0.4272406549544
1.2 0.4272406549544 0.4313944087438 0.4272406549544
1.21 0.4272406549544 0.4325267754548 0.4272406549544
1.22 0.4272406549544 0.4337491662178 0.4272406549544
1.23 0.4272406549544 0.4350508940363 0.4272406549544
1.24 0.4272406549544 0.4364224460502 0.4272406549544
1.25 0.4272406549544 0.4378553181698 0.4272406549544
1.257284146249 0.4272406549544 0.4389332439067 0.4272406549544
1.26 0.4272406549544 0.4393418774671 0.4272439489448
1.27 0.4272406549544 0.4408752466993 0.4273108329718
1.28 0.4272406549544 0.4424492066452 0.4274584345078
1.29 0.4272406549544 0.444058112894 0.427680156919
1.3 0.4272406549544 0.4456968244419 0.4279700001355
1.31 0.4272406549544 0.4473606419936 0.4283224951413
1.32 0.4272406549544 0.4490452542735 0.4287326471361
1.33 0.4272406549544 0.4507466909682 0.4291958860132
1.34 0.4272406549544 0.4524612811618 0.4297080230402
1.35 0.4272406549544 0.4541856163105 0.4302652128283
1.36 0.4272406549544 0.4559165169451 0.4308639198298
1.366025403784 0.4272406549544 0.4569613684412 0.4312433350979
1.37 0.4272406549544 0.4576510023938 0.4315008887329
1.38 0.4272406549544 0.4593862629031 0.4321731182197
1.39 0.4272406549544 0.4611196335978 0.4328778376434
1.4 0.4272406549544 0.4628485698205 0.4336124862432
1.41 0.4272406549544 0.4645706236207 0.4343746945755
1.42 0.4272406549544 0.4662834219923 0.4351622678864
1.43 0.4272406549544 0.4679846511283 0.4359731711885
1.44 0.4272406549544 0.4696720776047 0.4368055158397
1.45 0.4272406549544 0.4713441722833 0.4376575474475
1.46 0.4272406549544 0.4730008722523 0.4385276349486
1.47 0.4272406549544 0.4746423487165 0.4394142607287
1.48 0.4272406549544 0.4762687715459 0.4403160116706
1.49 0.4272406549544 0.4778803092509 0.4412315710275
1.5 0.4272406549544 0.4794771289581 0.442159711035
1.51 0.4272406549544 0.4810593963894 0.4430992861824
1.52 0.4272406549544 0.4826272758415 0.4440492270777
1.53 0.4272406549544 0.4841809301683 0.4450085348433
1.54 0.4272406549544 0.4857205207639 0.4459762759916
1.55 0.4272406549544 0.4872462075485 0.4469515777316
1.56 0.4272406549544 0.4887581489541 0.4479336236652
1.57 0.4272406549544 0.4902565019136 0.448921649836
1.58 0.4272406549544 0.4917414218498 0.4499149410977
1.59 0.4272406549544 0.4932130626665 0.4509128277712
1.6 0.4272406549544 0.4946715767408 0.4519146825656
1.65 0.4272406549544 0.5017724715957 0.4569641500572
1.7 0.4272406549544 0.5085671685822 0.4620386877438
1.75 0.4272406549544 0.515072978834 0.467093871064
1.8 0.4272406549544 0.5213062559057 0.4720975260062
1.85 0.4272406549544 0.5272824147827 0.4770264873672
1.9 0.4272406549544 0.5330159593784 0.4818642816335
1.95 0.4272406549544 0.5385205161935 0.4865994449598
2 0.4272406549544 0.543808872221 0.4912242857772
2.05 0.4272406549544 0.5488930155373 0.4957339639831
2.1 0.4272406549544 0.5537841773366 0.5001257989332
2.15 0.4272406549544 0.5584928744254 0.5043987450026
2.2 0.4272406549544 0.5630289514255 0.5085529913214
2.25 0.4272406549544 0.5674016221122 0.5125896544915
2.3 0.4272406549544 0.5716195094719 0.5165105415722
2.35 0.4272406549544 0.5756906841822 0.5203179666066
2.4 0.4272406549544 0.5796227013197 0.5240146082335
2.45 0.4272406549544 0.5834226351735 0.5276033990289
2.5 0.4272406549544 0.5870971121087 0.5310874394843
2.55 0.4272406549544 0.5906523414657 0.5344699312043
2.6 0.4272406549544 0.5940941445182 0.5377541251595
2.65 0.4272406549544 0.5974279815403 0.5409432817683
2.7 0.4272406549544 0.6006589770467 0.5440406403
2.75 0.4272406549544 0.6037919432888 0.5470493956365
2.8 0.4272406549544 0.6068314020916 0.5499726808495
2.85 0.4272406549544 0.6097816051253 0.5528135543785
2.9 0.4272406549544 0.6126465527046 0.555574990845
2.95 0.4272406549544 0.6154300112091 0.5582598747405
3 0.4272406549544 0.618135529217 0.5608709963779
3.1 0.4272406549544 0.6233259375488 0.5658826310152
3.2 0.4272406549544 0.6282423506609 0.5706302798361
3.3 0.4272406549544 0.6329067037447 0.5751327956812
3.4 0.4272406549544 0.6373386326457 0.5794075579253
3.5 0.4272406549544 0.6415557638628 0.5834705547697
3.6 0.4272406549544 0.6455739633521 0.5873364769415
3.7 0.4272406549544 0.649407550334 0.5910188151642
3.8 0.4272406549544 0.6530694813848 0.5945299566837
3.9 0.4272406549544 0.6565715092936 0.5978812780341
4 0.4272406549544 0.6599243204697 0.601083232469
4.1 0.4272406549544 0.6631376540963 0.6041454312826
4.2 0.4272406549544 0.6662204057256 0.607076718758
4.3 0.4272406549544 0.6691807175855 0.609885240796
4.4 0.4272406549544 0.6720260575133 0.6125785074736
4.5 0.4272406549544 0.6747632881351 0.6151634498858
4.6 0.4272406549544 0.6773987276556 0.6176464716824
4.7 0.4272406549544 0.6799382034176 0.6200334957274
4.8 0.4272406549544 0.6823870992123 0.6223300063061
4.9 0.4272406549544 0.6847503971745 0.624541087291
5 0.4272406549544 0.6870327149744 0.6266714566477
5.1 0.4272406549544 0.6892383389134 0.628725497641
5.2 0.4272406549544 0.6913712534422 0.6307072870659
5.3 0.4272406549544 0.693435167548 0.6326206208017
5.4 0.4272406549544 0.6954335383945 0.6344690369596
5.5 0.4272406549544 0.6973695925445 0.6362558368668
5.6 0.4272406549544 0.6992463450519 0.6379841041051
5.7 0.4272406549544 0.7010666166695 0.6396567218005
5.8 0.4272406549544 0.7028330493896 0.6412763883403
5.9 0.4272406549544 0.7045481205029 0.6428456316746
6 0.4272406549544 0.7062141553403 0.6443668223421
}\sdpiorderdata
\begin{tikzpicture}[baseline=(current axis.north)]
\begin{axis}[
name=overview,width=\figureaxiswidth,height=\figureaxisheight,scale only axis=true,
axis lines=box,axis line style={black,line width=0.4pt},
tick align=inside,tick pos=left,major tick length=1.5pt,
tick style={black,line width=0.4pt},minor tick num=0,grid=none,
label style={font=\small},
xlabel style={text height=1.7ex,text depth=.4ex},tick label style={font=\footnotesize},
legend style={font=\fontsize{7.5}{8.5}\selectfont,draw=black,fill=white,
 line width=0.4pt,at={(0.975,0.975)},anchor=north east,
 inner sep=1.5pt,row sep=.4pt,nodes={inner xsep=1pt,inner ysep=0pt}},
legend cell align=left,line width=0.65pt,mark size=1.3pt,
xmin=0,xmax=6,ymin=0.2,ymax=1,
xtick={0,1,2,3,4,5,6},ytick={0.2,0.4,0.6,0.8,1},
xlabel={R\'enyi order $\rho$},ylabel={SDPI coefficient},
title={5-ary randomized response, $\varepsilon=2$},title style={font=\small},
unbounded coords=jump,clip marker paths=true,
]
\addplot[uppermagenta,solid,mark=none,forget plot]
 table[x=rho,y=jeffreys] {\sdpiorderdata};
\addplot[upperblue,solid,mark=none,forget plot]
 table[x=rho,y=renyi] {\sdpiorderdata};
\addplot[uppergreen,dashed,mark=none,forget plot]
 table[x=rho,y=chi] {\sdpiorderdata};
\addplot[upperblue,only marks,mark=asterisk,forget plot]
 coordinates {(0.25,0.4272406549544) (0.75,0.4272406549544) (1.25,0.4378553181698) (1.75,0.515072978834) (2.5,0.5870971121087) (3.5,0.6415557638628) (4.5,0.6747632881351) (5.5,0.6973695925445)};
\addplot[uppermagenta,only marks,mark=o,mark options={fill=white},forget plot]
 coordinates {(0.5,0.4272406549544) (1,0.4272406549544) (1.5,0.442159711035) (2,0.4912242857772) (3,0.5608709963779) (4,0.601083232469) (5,0.6266714566477) (6,0.6443668223421)};
\addlegendimage{upperblue,solid,mark=asterisk}
\addlegendentry{R\'enyi $\eta_\rho(W)$}
\addlegendimage{uppermagenta,solid,mark=o,mark options={fill=white}}
\addlegendentry{Jeffreys-R\'enyi $\eta^{\mathrm J}_\rho(W)$}
\addlegendimage{uppergreen,dashed,mark=none}
\addlegendentry{Chi-squared $\eta_{\chi^2}(W)$}
\end{axis}
\end{tikzpicture}
\endgroup
\caption{SDPI coefficients for a 5-ary symmetric channel
(randomized response) at $\varepsilon=2$.}
\label{fig:rr5-orders}
\par\medskip
\centering
\begingroup
\providecommand{\figureaxiswidth}{6.6cm}
\providecommand{\figureaxisheight}{5.94cm}
\ifdefined\hypersetup\hypersetup{hidelinks}\fi
\definecolor{upperblue}{RGB}{0,0,255}
\definecolor{uppermagenta}{RGB}{153,0,153}
\definecolor{uppergreen}{RGB}{0,140,0}
\definecolor{upperred}{RGB}{255,0,0}
\pgfplotstableread{
rho chi renyi jeffreys
0.05 0.580025658386 0.580025658386 0.580025658386
0.1 0.580025658386 0.580025658386 0.580025658386
0.15 0.580025658386 0.580025658386 0.580025658386
0.2 0.580025658386 0.580025658386 0.580025658386
0.25 0.580025658386 0.580025658386 0.580025658386
0.3 0.580025658386 0.580025658386 0.580025658386
0.35 0.580025658386 0.580025658386 0.580025658386
0.4 0.580025658386 0.580025658386 0.580025658386
0.45 0.580025658386 0.580025658386 0.580025658386
0.5 0.580025658386 0.580025658386 0.580025658386
0.55 0.580025658386 0.580025658386 0.580025658386
0.6 0.580025658386 0.580025658386 0.580025658386
0.65 0.580025658386 0.580025658386 0.580025658386
0.7 0.580025658386 0.580025658386 0.580025658386
0.75 0.580025658386 0.580025658386 0.580025658386
0.8 0.580025658386 0.580025658386 0.580025658386
0.85 0.580025658386 0.580025658386 0.580025658386
0.9 0.580025658386 0.580025658386 0.580025658386
0.95 0.580025658386 0.580025658386 0.580025658386
1 0.580025658386 0.580025658386 0.580025658386
1.01 0.580025658386 0.580025658386 0.580025658386
1.02 0.580025658386 0.580025658386 0.580025658386
1.03 0.580025658386 0.580025658386 0.580025658386
1.04 0.580025658386 0.580025658386 0.580025658386
1.05 0.580025658386 0.580025658386 0.580025658386
1.06 0.580025658386 0.580025658386 0.580025658386
1.07 0.580025658386 0.580025658386 0.580025658386
1.08 0.580025658386 0.580025658386 0.580025658386
1.09 0.580025658386 0.580025658386 0.580025658386
1.1 0.580025658386 0.580025658386 0.580025658386
1.11 0.580025658386 0.580025658386 0.580025658386
1.12 0.580025658386 0.580025658386 0.580025658386
1.13 0.580025658386 0.580025658386 0.580025658386
1.14 0.580025658386 0.580025658386 0.580025658386
1.15 0.580025658386 0.580025658386 0.580025658386
1.16 0.580025658386 0.580025658386 0.580025658386
1.17 0.580025658386 0.580025658386 0.580025658386
1.18 0.580025658386 0.5801071482376 0.580025658386
1.19 0.580025658386 0.5803676461969 0.580025658386
1.2 0.580025658386 0.5807874358817 0.580025658386
1.21 0.580025658386 0.5813486457924 0.580025658386
1.22 0.580025658386 0.582035539137 0.580025658386
1.23 0.580025658386 0.5828341989089 0.580025658386
1.24 0.580025658386 0.5837322695813 0.580025658386
1.25 0.580025658386 0.5847187432317 0.580025658386
1.257284146249 0.580025658386 0.5854872810038 0.580025658386
1.26 0.580025658386 0.5857837809443 0.580025658386
1.27 0.580025658386 0.5869185625232 0.580025658386
1.28 0.580025658386 0.5881151591375 0.580025658386
1.29 0.580025658386 0.5893664247048 0.580025658386
1.3 0.580025658386 0.5906659027018 0.580025658386
1.31 0.580025658386 0.5920077457651 0.580025658386
1.32 0.580025658386 0.59338664596 0.580025658386
1.33 0.580025658386 0.5947977739949 0.580025658386
1.34 0.580025658386 0.596236725972 0.580025658386
1.35 0.580025658386 0.5976994765086 0.580025658386
1.36 0.580025658386 0.5991823372608 0.580025658386
1.366025403784 0.580025658386 0.6000840993363 0.580025658386
1.37 0.580025658386 0.6006819200308 0.5800296766476
1.38 0.580025658386 0.6021951037658 0.5800740938305
1.39 0.580025658386 0.6037190048487 0.5801647086577
1.4 0.580025658386 0.6052509501561 0.5802981226416
1.41 0.580025658386 0.6067884524117 0.5804711905561
1.42 0.580025658386 0.608329187399 0.5806809989511
1.43 0.580025658386 0.6098709726098 0.5809248467724
1.44 0.580025658386 0.6114117468932 0.5812002278489
1.45 0.580025658386 0.6129495506236 0.5815048150422
1.46 0.580025658386 0.6144825058005 0.5818364458765
1.47 0.580025658386 0.6160087952924 0.5821931094915
1.48 0.580025658386 0.6175266400392 0.582572934778
1.49 0.580025658386 0.6190342722112 0.5829741795754
1.5 0.580025658386 0.620529900437 0.5833952208214
1.51 0.580025658386 0.6220116579877 0.5838345455591
1.52 0.580025658386 0.6234775037177 0.5842907427162
1.53 0.580025658386 0.6249252912453 0.5847624955812
1.54 0.580025658386 0.6263545528471 0.5852485749095
1.55 0.580025658386 0.6277655901329 0.5857478325995
1.56 0.580025658386 0.6291587011356 0.5862591958856
1.57 0.580025658386 0.6305341788068 0.5867816619995
1.58 0.580025658386 0.6318923110773 0.5873142932578
1.59 0.580025658386 0.6332333809195 0.5878562125378
1.6 0.580025658386 0.6345576664104 0.5884065991055
1.65 0.580025658386 0.6409367267829 0.5912603015471
1.7 0.580025658386 0.6469351896394 0.5942290181667
1.75 0.580025658386 0.6525827040767 0.5972550249773
1.8 0.580025658386 0.6579063603561 0.6002965522013
1.85 0.580025658386 0.662930896709 0.603323424006
1.9 0.580025658386 0.6676788980985 0.6063139666286
1.95 0.580025658386 0.6721709842016 0.609252786647
2 0.580025658386 0.6764259850751 0.612129155971
2.05 0.580025658386 0.680461103828 0.6149358260168
2.1 0.580025658386 0.6842920662194 0.6176681493846
2.15 0.580025658386 0.6879332575007 0.6203234243907
2.2 0.580025658386 0.6913978470793 0.6229004027551
2.25 0.580025658386 0.6946979017326 0.6253989178325
2.3 0.580025658386 0.6978444881841 0.62781960263
2.35 0.580025658386 0.7008477658795 0.6301636751879
2.4 0.580025658386 0.7037170707954 0.6324327748281
2.45 0.580025658386 0.7064609910851 0.6346288370339
2.5 0.580025658386 0.7090874353233 0.6367539978144
2.55 0.580025658386 0.7116036940582 0.6388105206732
2.6 0.580025658386 0.7140164953303 0.6408007409677
2.65 0.580025658386 0.716332054756 0.6427270236931
2.7 0.580025658386 0.7185561207255 0.6445917316507
2.75 0.580025658386 0.7206940152097 0.6463972016669
2.8 0.580025658386 0.7227506706242 0.6481457270582
2.85 0.580025658386 0.724730663153 0.6498395449439
2.9 0.580025658386 0.7266382428952 0.6514808273207
2.95 0.580025658386 0.7284773611565 0.6530716750506
3 0.580025658386 0.7302516951797 0.6546141141004
3.1 0.580025658386 0.7336194816604 0.6575614847063
3.2 0.580025658386 0.7367663411469 0.6603376025564
3.3 0.580025658386 0.7397138649518 0.6629559153982
3.4 0.580025658386 0.7424809673296 0.6654287113697
3.5 0.580025658386 0.7450842766997 0.6677671944997
3.6 0.580025658386 0.7475384622524 0.6699815684202
3.7 0.580025658386 0.7498565076624 0.6720811215473
3.8 0.580025658386 0.7520499413474 0.6740743098019
3.9 0.580025658386 0.7541290308966 0.6759688347071
4 0.580025658386 0.7561029478436 0.6777717157935
4.1 0.580025658386 0.757979907807 0.6794893569224
4.2 0.580025658386 0.7597672900924 0.6811276065411
4.3 0.580025658386 0.7614717401129 0.6826918121197
4.4 0.580025658386 0.7630992573817 0.6841868691447
4.5 0.580025658386 0.7646552713488 0.685617265105
4.6 0.580025658386 0.7661447069635 0.6869871189196
4.7 0.580025658386 0.767572041522 0.6883002162488
4.8 0.580025658386 0.7689413541007 0.6895600411106
4.9 0.580025658386 0.7702563686629 0.6907698041868
5 0.580025658386 0.7715204917493 0.6919324681796
5.1 0.580025658386 0.7727368455186 0.6930507705348
5.2 0.580025658386 0.7739082967864 0.6941272438248
5.3 0.580025658386 0.7750374826088 0.6951642340471
5.4 0.580025658386 0.7761268328748 0.6961639170683
5.5 0.580025658386 0.7771785903043 0.6971283134188
5.6 0.580025658386 0.7781948281883 0.6980593016171
5.7 0.580025658386 0.7791774661601 0.6989586301866
5.8 0.580025658386 0.7801282842459 0.6998279285034
5.9 0.580025658386 0.781048935408 0.7006687166041
6 0.580025658386 0.7819409567632 0.7014824140614
}\sdpiorderdata
\begin{tikzpicture}[baseline=(current axis.north)]
\begin{axis}[
name=overview,width=\figureaxiswidth,height=\figureaxisheight,scale only axis=true,
axis lines=box,axis line style={black,line width=0.4pt},
tick align=inside,tick pos=left,major tick length=1.5pt,
tick style={black,line width=0.4pt},minor tick num=0,grid=none,
label style={font=\small},
xlabel style={text height=1.7ex,text depth=.4ex},tick label style={font=\footnotesize},
legend style={font=\fontsize{7.5}{8.5}\selectfont,draw=black,fill=white,
 line width=0.4pt,at={(0.975,0.975)},anchor=north east,
 inner sep=1.5pt,row sep=.4pt,nodes={inner xsep=1pt,inner ysep=0pt}},
legend cell align=left,line width=0.65pt,mark size=1.3pt,
xmin=0,xmax=6,ymin=0.45,ymax=1,
xtick={0,1,2,3,4,5,6},ytick={0.4,0.6,0.8,1},
xlabel={R\'enyi order $\rho$},ylabel={SDPI coefficient},
title={Binary mechanism: $|\mathcal X|=5$, $\varepsilon=2$},title style={font=\small},
unbounded coords=jump,clip marker paths=true,
]
\addplot[uppermagenta,solid,mark=none,forget plot]
 table[x=rho,y=jeffreys] {\sdpiorderdata};
\addplot[upperblue,solid,mark=none,forget plot]
 table[x=rho,y=renyi] {\sdpiorderdata};
\addplot[uppergreen,dashed,mark=none,forget plot]
 table[x=rho,y=chi] {\sdpiorderdata};
\addplot[upperblue,only marks,mark=asterisk,forget plot]
 coordinates {(0.25,0.580025658386) (0.75,0.580025658386) (1.25,0.5847187432317) (1.75,0.6525827040767) (2.5,0.7090874353233) (3.5,0.7450842766997) (4.5,0.7646552713488) (5.5,0.7771785903043)};
\addplot[uppermagenta,only marks,mark=o,mark options={fill=white},forget plot]
 coordinates {(0.5,0.580025658386) (1,0.580025658386) (1.5,0.5833952208214) (2,0.612129155971) (3,0.6546141141004) (4,0.6777717157935) (5,0.6919324681796) (6,0.7014824140614)};
\addlegendimage{upperblue,solid,mark=asterisk}
\addlegendentry{R\'enyi $\eta_\rho(W)$}
\addlegendimage{uppermagenta,solid,mark=o,mark options={fill=white}}
\addlegendentry{Jeffreys-R\'enyi $\eta^{\mathrm J}_\rho(W)$}
\addlegendimage{uppergreen,dashed,mark=none}
\addlegendentry{Chi-squared $\eta_{\chi^2}(W)$}
\end{axis}
\end{tikzpicture}
\endgroup
\caption{SDPI coefficients of the binary mechanism $M_\varepsilon$ with
five inputs at $\varepsilon=2$, which equal those of the BSC $B$. The
Jeffreys-R\'enyi SDPI coefficient equals its order-one value up to $\rho_\star$.}
\label{fig:binary5-orders}
\vspace*{-5mm}
\end{figure}

In this section, we illustrate our results from Thms.~\ref{thm:binary},~\ref{thm:order} and~\ref{thm:symmetric}, numerically for two privacy mechanisms. We also compare the supremum of the orders at which each coefficient is equal to its order-one value with $\rho_c(W_\varepsilon)$ in~\eqref{eq:rhoc}, which we conjecture to be exact for $q\geq 3$ (Conjecture~\ref{conj:q-threshold}).

We consider two $\varepsilon$-locally differentially private mechanisms~\cite{kairouz2016extremal}, with parameter $\varepsilon>0$. Each mechanism satisfies
\[
 W(y|x)\leq e^\varepsilon W(y|x'),
\]
for every $x,x'\in\X$ and $y\in\Y$. The $q$-ary randomized-response mechanism $W_\varepsilon$ is a $q$-ary symmetric channel with $v=e^\varepsilon/(e^\varepsilon+q-1)$ and $u=1/(e^\varepsilon+q-1)$.

The binary mechanism $M_\varepsilon$ on $\mathcal{X}=\{1,\ldots,5\}$ groups the inputs into $\{1,2\}$ and $\{3,4,5\}$, and then applies a binary symmetric channel (BSC) $B$ with crossover probability $1/(1+e^\varepsilon)$ to the group of the input. Its SDPI coefficients equal those of the BSC, i.e.,
$\eta_{\chi^2}(M_\varepsilon)=\eta_{\chi^2}(B)$, and for every
$\rho\in(0,\infty]$,
\begin{align*}
  \eta_{\rho}(M_\varepsilon)=\eta_{\rho}(B),\\
  \eta^{\mathrm{J}}_{\rho}(M_\varepsilon)=\eta^{\mathrm{J}}_{\rho}(B).
\end{align*}
Indeed, for any input pair, the output PMFs are those of $B$ applied to the grouped input PMFs, and grouping cannot increase the input divergence. Conversely, input PMFs supported on $\{1,3\}$ use one symbol from each group, and on them $M_\varepsilon$ is exactly $B$.

On any two selected inputs, merging the other $q-2$ output symbols makes $W_\varepsilon$ equivalent to a BSC with crossover probability $u/(u+v)=1/(1+e^\varepsilon)$, followed by an independent erasure with probability $(q-2)u$. This is the same BSC as in the binary mechanism. Thus, after the binary reduction, comparing the two mechanisms isolates effect of this erasure.

For $0<\rho\leq 1$, the values of all three SDPI coefficients are exact by Thms.~\ref{thm:binary} and~\ref{thm:symmetric}, and~\cite[Thm.~8] {vandenbroucque2026}. For the BSC, Lemma~\ref{lem:bsc} also gives $\etaJ_\rho=\eta_{\chi^2}$ up to $\rho_\star$. The remaining values are numerical lower estimates obtained using the binary reductions in Thm.~\ref{thm:binary} and~\cite[Thm.~6]{vandenbroucque2026}, with~\eqref{eq:bsc-ratio} for the BSC Jeffreys-R\'enyi SDPI coefficient.

Figs.~\ref{fig:rr5-orders} and~\ref{fig:binary5-orders} compare the three coefficients for 5-ary randomized response and the binary mechanism at $\varepsilon=2$. They coincide for $0<\rho\leq1$, with a visible gap between the directional and Jeffreys-R\'enyi curves at larger orders.

\begin{figure}[!t]
\centering
\input{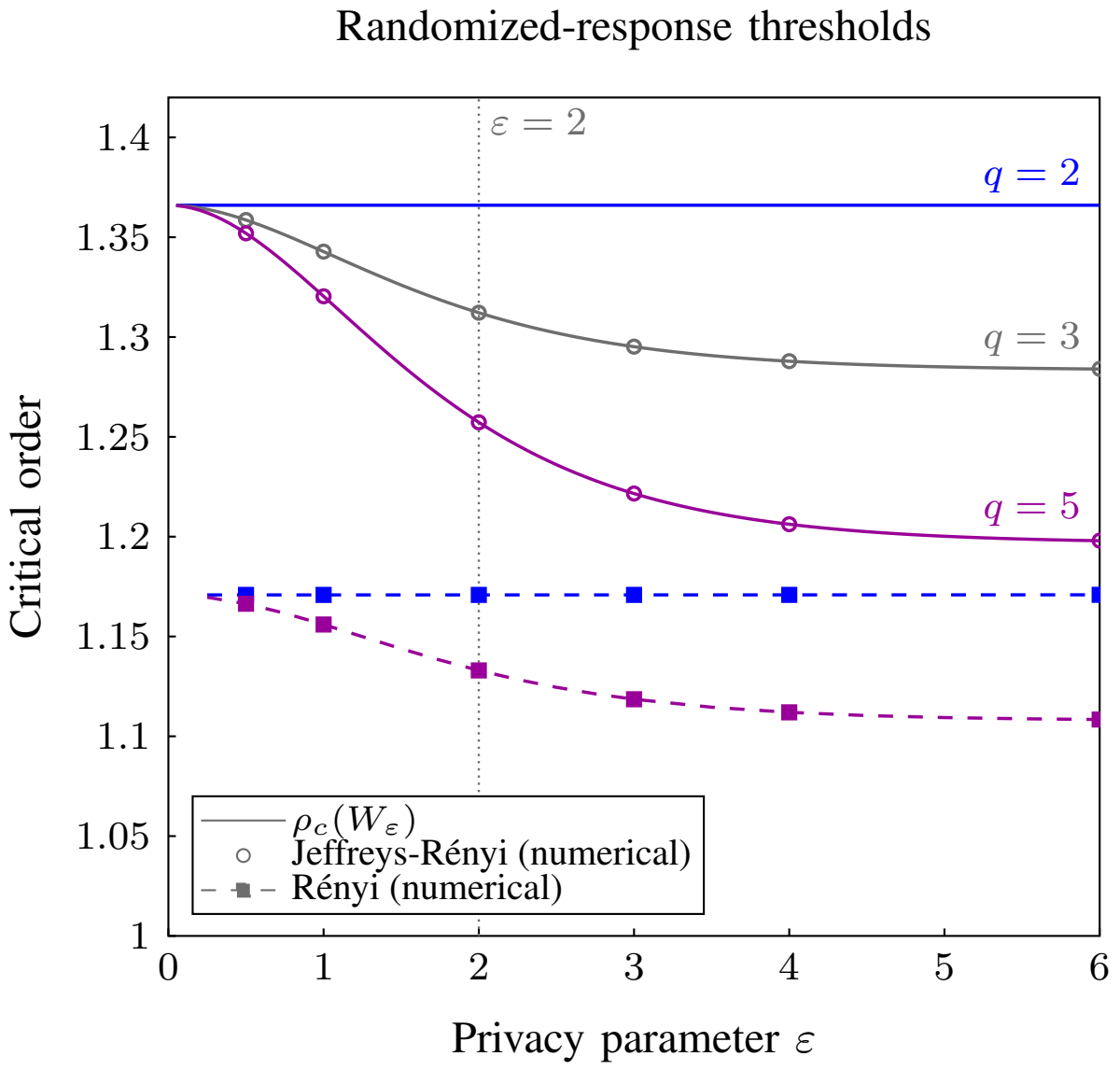}
\caption{Critical orders as a function of $\varepsilon$ for $q$-ary randomized response. Solid curves show $\rho_c(W_\varepsilon)$ from (7), which is exact for $q=2$ and an upper bound for $q\ge 3$. Circles show numerical Jeffreys-R\'enyi critical orders for $q=3,5$, and dashed curves with squares show numerical directional R\'enyi critical orders for $q=2,5$. The dotted line marks $\varepsilon=2$.}
\label{fig:privacy-thresholds}
\vspace*{-5mm}
\end{figure}

By Thm.~2 and~\cite[Cor.~2(a)]{vandenbroucque2026}, the orders at which either coefficient equals its order-one value form an initial interval. We call its endpoint the critical order. Fig.~\ref{fig:privacy-thresholds} compares numerical estimates of the critical orders with $\rho_c(W_\varepsilon)$ as $\varepsilon$ varies. We estimate each critical order by bisection in $\rho$. At each tested order, we compute the coefficient by a grid search over the two input probabilities followed by local refinement, and treat the order as larger than the critical order if the computed value exceeds $\eta_{\chi^2}(W_\varepsilon)$ by more than a small relative tolerance. An order at which the coefficient exceeds its order-one value bounds the critical order from above, but failing to find one does not imply that the equality holds.

For the Jeffreys-R\'enyi SDPI coefficient, the estimated critical orders for $q=3$ and $q=5$ closely match $\rho_c(W_\varepsilon)$ at all tested privacy levels, which is consistent with Conjecture~\ref{conj:q-threshold}. For $q=2$ and $q=5$, the estimated critical order is lower for the directional Rényi SDPI coefficient than for the Jeffreys-R\'enyi SDPI coefficient.
\section{Conclusion}\label{sec:discussion}

In this work, we showed that, at every finite positive order, the Jeffreys-R\'enyi SDPI coefficient can be approached by input PMFs supported on a common pair of
symbols. It is equal to the chi-squared SDPI coefficient for $0<\rho\leq 1$. We also
showed that the coefficient is non-decreasing in the order $\rho$ on
$(0,\infty]$. For $\rho>1$, our binary reduction combines a normalization
of the two power sums with the product inequality in Lemma~\ref{lem:product}. We then studied the Jeffreys-R\'enyi SDPI coefficient of $q$-ary symmetric channels and showed that it is strictly smaller than its order-infinity value at every finite order $\rho$. For $q=2$, it is equal to its order-one value exactly for $0<\rho\le\rho_\star$, whereas for $q\geq 3$ it exceeds this value at every finite order above $\rho_c(W)<\rho_\star$. In our numerical examples, we also observe that the critical order of the Jeffreys-R\'enyi SDPI coefficient is larger than that of the directional R\'enyi SDPI coefficient.
\smallbreak
Our results leave open the exact critical order for $q$-ary symmetric channels with $q\geq 3$. In Conjecture~\ref{conj:q-threshold}, we conjecture that it is equal to $\rho_c(W)$. Our numerical searches over binary input pairs, for $q\in \{3,4,5,10,30,100,1000\}$ and for $v$ both above and below $1/q$, did not find any counterexample. Moreover, for $q=2$ and $\rho>\rho_\star$, we only have the one-dimensional supremum in~$(22)$, and a closed form for $\eta^{\mathrm{J}}_\rho(W)$ is still open. Finally, in our computations, the critical order of the directional R\'enyi coefficient of a BSC does not seem to depend on the crossover probability. An exact characterization of this order would explain this observation.
\smallbreak
We see several directions for future work. First, one can study the input-dependent Jeffreys-R\'enyi SDPI coefficient, in which one of the two input PMFs is fixed, as was done for the directional R\'enyi divergence in~\cite{vandenbroucque2026}. Another question is how $\eta^{\mathrm{J}}_\rho$ behaves for product channels when $\rho>1$. Since both input PMFs are optimized over arbitrary joint distributions, the coefficient of a product channel can exceed the maximum of the component coefficients. It would therefore be useful to derive bounds on the product-channel coefficient in terms of the component coefficients. It would also be interesting to extend the binary reduction to weighted sums $\lambda\mathsf{D}_\rho(P_0\|P_1)+(1-\lambda)\mathsf{D}_\rho(P_1\|P_0)$, for which the normalization factor in the proof of Thm.~\ref{thm:binary} enters with an order-dependent power, and to the symmetric Petz-R\'enyi divergence for quantum channels~\cite{salazar2024}. Finally, it would be also useful to study whether finite-order contraction bounds yield sharper bounds on the localization error in locally private change-point detection~\cite{yadav2026}.

\section*{Acknowledgment}
The author would like to thank Sidharth Chandak (Apple Inc.) and Adrien Vandenbroucque (EPFL) for intriguing discussions on Thm.~\ref{thm:binary}. The author used OpenAI's ChatGPT to assist with numerical simulations, check derivations, and polish the text.

\bibliographystyle{IEEEtran}
\bibliography{ref}
\newpage
\appendices

\section{Binary Reduction}\label{sec:finite}

\begin{proof}[Proof of Thm.~\ref{thm:binary}]
We will prove our result separately for $0<\rho\leq 1$, where we compare with the chi-squared coefficient, and for $\rho>1$, where we use our Lemma~\ref{lem:product}.

\subsection{Case I: Orders $0<\rho\leq1$}
For $R\ll P_1$, the chi-squared divergence is
\begin{equation}
 \chi^2(R\|P_1)=\sum_{x\in\supp(P_1)}
                      \frac{(R(x)-P_1(x))^2}{P_1(x)},
 \label{eq:chi}
\end{equation}
and it is infinite otherwise. Set $c_{\chi^2}=\eta_{\chi^2}(W)\in[0,1]$.

For $0<\rho<1$, we follow the Hellinger argument of Vandenbroucque et al.~\cite[proof of Thm.~8]{vandenbroucque2026} for directional R\'enyi divergence. By~\eqref{eq:renyi}, $\Div{\rho}=\phi_\rho\circ\mathcal H_\rho$, where
\[
 \begin{aligned}
 \mathcal H_\rho(P_0\|P_1)
 &=\frac{1-\sum_x P_0(x)^\rho P_1(x)^{1-\rho}}{1-\rho},\\
 \phi_\rho(t)&=-\frac{\log(1-(1-\rho)t)}{1-\rho}.
 \end{aligned}
\]
The order-$\rho$ Hellinger divergence $\mathcal H_\rho$ has generator $f_\rho(s)=(1-s^\rho)/(1-\rho)$, which is operator convex on $(0,\infty)$ since $s\mapsto s^\rho$ is operator concave. Thus $\eta_{\mathcal H_\rho}(W)=c_{\chi^2}$ by~\cite[Thm.~1]{choi1994} (see also Raginsky~\cite[Cor.~III.1]{raginsky2016}).

For $0\leq t<(1-\rho)^{-1}$, $\phi_\rho$ is increasing and convex, with $\phi_\rho(0)=0$. For each input pair with overlapping supports, let $t=\mathcal{H}_\rho(P_0\|P_1)$. Then, by monotonicity and convexity of $\phi_\rho$, we have that
\begin{equation}
 \Div{\rho}(Q_0\|Q_1)\leq\phi_\rho(c_{\chi^2}t)\leq c_{\chi^2}\Div{\rho}(P_0\|P_1).
 \label{eq:directional-upper}
\end{equation}
At $\rho=1$, the same bound follows from $\eta_{\mathrm{KL}}(W)=c_{\chi^2}$~\cite{ahlswede1976}. Adding the bounds in the two directions gives $\etaJ_\rho(W)\leq c_{\chi^2}$ for $0<\rho\leq1$.

For the reverse inequality, we adapt the perturbation argument of Jin, Esposito, and Gastpar~\cite[proof of Thm.~1]{jin2024} to the symmetric sum. Fix $R\ne P_1$ with $R\ll P_1$ and set
\[
 P_{0,t}=(1-t)P_1+tR,\qquad 0<t<1.
\]
Let $g=R/P_1-1$ on $\supp(P_1)$. Then $\E_{P_1}g=0$ and $\E_{P_1}g^2=\chi^2(R\|P_1)$. Since the support is finite, we can expand each power sum term by term. For $\rho\ne1$, the two power sums are $\E_{P_1}(1+tg)^k$ with
$k=\rho$ and $k=1-\rho$. Both linear terms vanish, and both quadratic terms equal $\rho(\rho-1)t^2\E_{P_1}g^2/2$. Taking logarithms and adding the two divergences gives us
\begin{equation}
 \Jdiv{\rho}(P_{0,t},P_1)
      =\rho t^2\chi^2(R\|P_1)+o(t^2).
 \label{eq:local}
\end{equation}
At $\rho=1$, the same expansion follows from the identity $\Jdiv{1}(P_{0,t},P_1)=\E_{P_1}[tg\log(1+tg)]$.

At the output, we have $P_{0,t}W=(1-t)P_1W+tRW$ and $RW\ll P_1W$. Applying~\eqref{eq:local} to the output PMFs and dividing by the corresponding input divergence, we obtain
\begin{equation}
 \lim_{t\to0}
 \frac{\Jdiv{\rho}(P_{0,t}W,P_1W)}{\Jdiv{\rho}(P_{0,t},P_1)}
 =\frac{\chi^2(RW\|P_1W)}{\chi^2(R\|P_1)}.
 \label{eq:local-ratio}
\end{equation}
The denominator on the right is positive since $R\ne P_1$. Moreover, because $R\ll P_1$, $P_{0,t}$ and $P_1$ have the same support, so this pair is admissible at every order.Taking the supremum over $R,P_1$ gives $\etaJ_\rho(W)\geq\eta_{\chi^2}(W)$ for every finite $\rho>0$. Together with the upper bound and~\cite[Thm.~8]{vandenbroucque2026}, this proves~\eqref{eq:chi-equality}.

By the binary reduction of Ordentlich and Polyanskiy~\cite[Thm.~2]{ordentlich2022}
applied to $\chi^2$, we can choose $R,P_1$ on two symbols with chi-squared ratio arbitrarily close to $c_{\chi^2}$. Since $R\ll P_1$ and $R\ne P_1$, both $P_1$ and $P_{0,t}$ assign positive mass to both symbols for $0<t<1$. Letting $t\to0$ in~\eqref{eq:local-ratio} proves~\eqref{eq:binary-sup} for $0<\rho\leq1$.

\subsection{Case II: Orders $\rho>1$}
Fix a finite $\rho>1$ and let $c_{\mathrm{bin}}$ denote the supremum over binary
input PMFs on the right-hand side of~\eqref{eq:binary-sup}. By data processing, $0\leq c_{\mathrm{bin}}\leq1$. Take any $P_0,P_1$ with $0<\Jdiv{\rho}(P_0,P_1)<\infty$. Since $\rho>1$, the two PMFs have a common support $\mathcal S=\supp(P_0)=\supp(P_1)$. Let $\lambda(x)=P_0(x)/P_1(x)>0$ for $x\in\mathcal S$. To apply Lemma~\ref{lem:product}, we fix $\lambda$ and vary the reference PMF over $\Delta(\mathcal{S})$. For each $z\in\Delta(\mathcal S)$, define
\begin{equation}
 \begin{aligned}
 u_z(x)&=\lambda(x)z(x),\qquad N(z)=\sum_{x\in\mathcal S}\lambda(x)z(x),\\
 P_{0,z}&=\frac{u_z}{N(z)},\qquad P_{1,z}=z.
 \end{aligned}
 \label{eq:reweight}
\end{equation}
We extend $z$ and $u_z$ by zero outside $\mathcal S$ when viewing them as vectors on $\X$. Since $\lambda$ is strictly positive, $N(z)>0$ and both PMFs in~\eqref{eq:reweight} have support $\supp(z)$. At $z=P_1$ we have $N(P_1)=1$ and recover $(P_0,P_1)$. On an edge of $\Delta(\mathcal S)$ we obtain a pair supported on at most two symbols.

For non-negative vectors $v,w$ with the same non-empty support, write
\[
 \mathcal P_\rho(v,w)=\sum_{j\in\supp(w)}v(j)^\rho w(j)^{1-\rho}.
\]
Before normalizing $u_z$, the two power sums at the input and the two at the output are
\begin{align}
 a_0(z)&=\mathcal P_\rho(u_z,z)=\sum_{x\in\mathcal S}\lambda(x)^\rho z(x),\nonumber\\
 a_1(z)&=\mathcal P_\rho(z,u_z)=\sum_{x\in\mathcal S}\lambda(x)^{1-\rho}z(x),
 \label{eq:ab}\\
 A_0(z)&=\mathcal P_\rho(u_zW,zW),\qquad
 A_1(z)=\mathcal P_\rho(zW,u_zW).
 \label{eq:AB}
\end{align}
Note that $a_0$, $a_1$, and $N$ are positive linear functions of $z$. Next, to handle outputs with zero probability, let us define
$\lambda_-=\min_{x\in\mathcal S}\lambda(x)$ and
$\lambda_+=\max_{x\in\mathcal S}\lambda(x)$. For every
$y\in\Y$,
\[
 \lambda_-(zW)(y)\leq(u_zW)(y)\leq \lambda_+(zW)(y).
\]
Thus $u_zW$ and $zW$ have the same support and their ratio lies in $[\lambda_-,\lambda_+]$. Since $\lambda_->0$, each summand in $A_0$ or $A_1$ tends to zero as $(zW)(y) \to 0$.

For $\rho>1$, the function $(v,w)\mapsto w(v/w)^\rho$ is jointly convex for $v,w>0$, as the perspective of the convex function $t\mapsto t^\rho$. By the bounds above, setting this function to zero at $v=w=0$ keeps it convex on all output pairs $((u_zW)(y),(zW)(y))$, and the same holds with $v$ and $w$ exchanged. Since each output coordinate is linear in $z$, summing over the outputs gives finite, strictly positive convex functions $A_0$ and $A_1$ on the closed simplex.

Normalizing $u_z$ by $N(z)$ multiplies $a_0$ and $A_0$ by $N^{-\rho}$, and $a_1$ and $A_1$ by $N^{\rho-1}$. Hence, the product is multiplied by $1/N$ at both the input and output. Substituting in Eqs.~\eqref{eq:ab} and~\eqref{eq:AB}, we obtain
\begin{align}
 \exp\bigl((\rho-1)\Jdiv{\rho}(P_{0,z},P_{1,z})\bigr)
      &=\frac{a_0a_1}{N},\nonumber\\
 \exp\bigl((\rho-1)\Jdiv{\rho}(P_{0,z}W,P_{1,z}W)\bigr)
      &=\frac{A_0A_1}{N}.
 \label{eq:normalization}
\end{align}
Since $\rho>1$, the SDPI with constant $c_{\mathrm{bin}}$ for the pair
$(P_{0,z},P_{1,z})$ is equivalent to
\begin{equation}
 A_0(z)A_1(z)\leq
 \underbrace{N(z)^{1-c_{\mathrm{bin}}}a_0(z)^{c_{\mathrm{bin}}}}_{G_1(z)}
 \underbrace{a_1(z)^{c_{\mathrm{bin}}}}_{G_2(z)}.
 \label{eq:product-bound}
\end{equation}
The weighted geometric mean $(N,a_0)\mapsto N^{1-c_{\mathrm{bin}}}a_0^{c_{\mathrm{bin}}}$ is concave on the positive quadrant. Also $a_1\mapsto a_1^{c_{\mathrm{bin}}}$ is concave on the positive half-line. It follows that $G_1$ and $G_2$ are strictly positive concave functions of $z$ for every $c_{\mathrm{bin}}\in[0,1]$.

Now, it remains to check~\eqref{eq:product-bound} when $z$ has at most two positive
coordinates. If $P_{0,z}\ne P_{1,z}$, the inequality follows from the definition of $c_{\mathrm{bin}}$. If $P_{0,z}=P_{1,z}$, the input and output divergences are both zero, so~\eqref{eq:normalization} gives equality. This includes the vertices of $\Delta(\mathcal S)$. Lemma~\ref{lem:product}, applied with $F_1=A_0$ and $F_2=A_1$, now gives~\eqref{eq:product-bound} for every $z\in\Delta(\mathcal S)$.
In particular, at $z=P_1$, we obtain
\[
 \Jdiv{\rho}(P_0W,P_1W)\leq c_{\mathrm{bin}}\Jdiv{\rho}(P_0,P_1).
\]
On taking the supremum over all $P_0,P_1$ in~\eqref{eq:coefficient}, we get
$\eta^{\mathrm{J}}_{\rho}(W)\le c_{\mathrm{bin}}$. The reverse inequality
holds since the binary pairs are included in the supremum in~\eqref{eq:coefficient}. This proves~\eqref{eq:binary-sup}
for $\rho>1$ and completes the proof of Thm.~\ref{thm:binary}.
\end{proof}

\section{Order Monotonicity}\label{app:order}
We first establish a convexity property, which is the main ingredient in our proof of Thm.~\ref{thm:order}.
\begin{samepage}
\begin{lemma}\label{lem:order-convex}
Let $M(z)=\sum_j c_j z^{e_j}$ be a finite sum with $c_j>0$ and $0\leq e_j\leq1$. For $\xi>1$, let $z=\xi+\sqrt{\xi^2-1}$ and $\Gamma(\xi)=\log[M(z)M(z^{-1})]$. For every $\delta\geq1$, $(\xi+\delta)\Gamma'(\xi)$ is convex as a function of $\nu=1/(\xi+\delta)$ on $0<\nu<1/(1+\delta)$. Moreover, it tends to $\max_j e_j-\min_j e_j$ as $\nu\to 0$, and with this value at $\nu=0$ it is convex on $0\le\nu<1/(1+\delta)$.
\end{lemma}
\end{samepage}

\begin{proof}
Let us define $\omega(z)=zM'(z)/M(z)$. Since $dz/d\xi=z/\sqrt{\xi^2-1}$,
\[
 \Gamma'(\xi)=\frac{\omega(z)-\omega(z^{-1})}{\sqrt{\xi^2-1}}.
\]
We use the principal branch for the powers $z^{e_j}$. For $z=Re^{\mathrm i\theta}$ with $R>0$ and $0<\theta<\pi$, the arguments of all summands of $M(z)$ lie in $[0,\theta]$. This sector has opening less than $\pi$, so $M(z)\ne0$. By conjugation, $M(z)\neq 0$ also for $\operatorname{Im}z<0$, and $M>0$ on the positive real axis. Hence, $\omega$ is holomorphic on $\mathbb{C}\setminus(-\infty,0]$. Writing $d_{jk}=e_j-e_k$ and combining the $(j,k)$ and $(k,j)$ terms gives
\[
 \operatorname{Im}\omega(z)=
 \frac{\sum_{j<k} c_j c_k R^{e_j+e_k}
                   d_{jk}\sin(\theta d_{jk})}{|M(z)|^2}
 \geq0,
\]
since $|\theta d_{jk}|<\pi$.

For real $z>0$, $\omega(z)$ is a nonnegative weighted average of the $e_j$, with limits $\min_j e_j$ at zero and $\max_j e_j$ at infinity. The characterization of complete Bernstein functions in~\cite[Thm.~6.2]{schilling2012} therefore gives
\[
 \omega(z)=\min_j e_j+bz+
             \int_{(0,\infty)}\frac{z}{z+t}\,\sigma(dt),
\]
where $b\geq0$, $\sigma$ is a positive measure, and $\int_{(0,\infty)}(1+t)^{-1}\sigma(dt)<\infty$. The finite limit at infinity forces $b=0$ and, by monotone convergence, $\sigma((0,\infty))=\max_j e_j-\min_j e_j$.

Since $b=0$, subtracting the representation at $z^{-1}$ from the one at
$z$ gives
\begin{equation*}
  \omega(z)-\omega(z^{-1})
  =\int_{(0,\infty)}\frac{t\,(z-z^{-1})}{(z+t)(z^{-1}+t)}\,\sigma(dt).
\end{equation*}
For $t>0$, let $T_t=(t+t^{-1})/2$. We have
$(z+t)(z^{-1}+t)=2t(\xi+T_t)$ and
$z-z^{-1}=2\sqrt{\xi^2-1}$. Substitution in $\Gamma'$ gives
\begin{align*}
 (\xi+\delta)\Gamma'(\xi)
 &=\int_{(0,\infty)} \frac{\xi+\delta}{\xi+T_t}\,\sigma(dt)\\
 &=\int_{(0,\infty)} \frac{1}{1+(T_t-\delta)\nu}\,
                         \sigma(dt).
\end{align*}
The integral is finite since $\sigma$ is finite and $T_t\geq1$. For each $t$, the denominator $1+(T_t-\delta)\nu$ is positive and affine in $\nu$. Its reciprocal is convex, and integrating against the positive measure $\sigma$ preserves convexity.
Finally, $\omega(z)\to\max_j e_j$ and $\omega(z^{-1})\to\min_j e_j$ as $z\to\infty$. The formula for $\Gamma'$ therefore gives
\[
 \lim_{\xi\to\infty}(\xi+\delta)\Gamma'(\xi)
 =\max_j e_j-\min_j e_j.
\]
Since this limit is finite, we can define the value at $\nu=0$ to be $\max_j e_j-\min_j e_j$, and the function remains convex on $0\leq\nu<1/(1+\delta)$.
\end{proof}

\begin{proof}[Proof of Thm.~\ref{thm:order}]
The claim in the thoerm is immediate when $\alpha=\beta$. First, suppose that $\beta<\infty$. For $0<\alpha\leq1$,~\eqref{eq:chi-equality} and the lower bound from~\eqref{eq:local-ratio} give $\etaJ_\alpha(W)=\eta_{\chi^2}(W)\leq\etaJ_\beta(W)$. It remains to consider $1<\alpha<\beta$. Let
$\kappa=\etaJ_\beta(W)$. By Thm.~\ref{thm:binary}, it suffices to prove the order-$\alpha$ SDPI with constant $\kappa$ for distinct $P_0,P_1$ with common support on two symbols.

Let $\ell_-<\ell_+$ be the two values of $\log(P_0/P_1)$ on the common input support $\mathcal S$, and let $L=\ell_+-\ell_-$. For $y\in\supp(Q_1)$, the output likelihood ratio satisfies
\[
 \frac{Q_0(y)}{Q_1(y)}
 =\sum_{x\in\mathcal S}\frac{P_1(x)W(y|x)}{Q_1(y)}
                     \frac{P_0(x)}{P_1(x)}.
\]
Thus the output log-likelihood ratios also lie in $[\ell_-,\ell_+]$.
For either pair $(R_0,R_1)=(P_0,P_1)$ or $(Q_0,Q_1)$, define $e_j=(\log(R_0(j)/R_1(j))-\ell_-)/L$ for $j\in\supp(R_1)$, and take the following sums over this support. Then $0\leq e_j\leq1$. Set
\[
 M_{R_0,R_1}(z)=\sum_j\sqrt{R_0(j)R_1(j)}\,z^{e_j},
 \qquad z_\rho=e^{(\rho-1/2)L}.
\]
Writing $R_0^\rho R_1^{1-\rho}=\sqrt{R_0R_1}(R_0/R_1)^{\rho-1/2}$ in each summand of~\eqref{eq:renyi} shows that the two power sums have factors $e^{(\rho-1/2)\ell_-}$ and $e^{-(\rho-1/2)\ell_-}$. These cancel in the product, giving
\begin{equation}
 (\rho-1)\Jdiv{\rho}(R_0,R_1)
 =\log\!\big[M_{R_0,R_1}(z_\rho)M_{R_0,R_1}(z_\rho^{-1})\big].
 \label{eq:order-product}
\end{equation}

Write $\xi_\rho=(z_\rho+z_\rho^{-1})/2=\cosh((\rho-1/2)L)$. At the input, the exponents are $0$ and $1$, so $M_{P_0,P_1}(z)=c_0+c_1z$ for some $c_0,c_1>0$. The input product in~\eqref{eq:order-product} equals $2c_0c_1(\xi_\rho+\delta)$,
where $\delta=(c_0^2+c_1^2)/(2c_0c_1)\geq1$. At $\rho=1$ this product
equals one. Hence its logarithm is $\Phi(\xi_\rho)$, where
\[
 \Phi(\xi)=\log\frac{\xi+\delta}{\xi_1+\delta}.
\]
For the output, let $\Gamma(\xi)=\log[M_{Q_0,Q_1}(z)M_{Q_0,Q_1}(z^{-1})]$
with $z=\xi+\sqrt{\xi^2-1}$. Let $E=\Gamma-\kappa\Phi$. Then
\[
 E(\xi_\rho)=(\rho-1)
 \big[\Jdiv{\rho}(Q_0,Q_1)-\kappa\Jdiv{\rho}(P_0,P_1)\big].
\]
By construction, $E(\xi_1)=0$, and the definition of $\kappa$ gives $E(\xi_\beta)\leq0$. To bound $E$ between these points, let $S(\xi)=(\xi+\delta)\Gamma'(\xi)$. Since $\Phi'(\xi)=1/(\xi+\delta)$, $E'(\xi)\leq0$ exactly when $S(\xi)\leq\kappa$. Taking $\rho\to1^+$ in the ratio of the two log products gives
\begin{align*}
 S(\xi_1)
 &=\lim_{\rho\to1^+}
   \frac{\Gamma(\xi_\rho)-\Gamma(\xi_1)}{\Phi(\xi_\rho)-\Phi(\xi_1)}\\
 &=\frac{\Jdiv{1}(Q_0,Q_1)}{\Jdiv{1}(P_0,P_1)}
 \leq\etaJ_1(W)\leq\kappa.
\end{align*}
By Lemma~\ref{lem:order-convex}, $S$ is convex as a function of $1/(\xi+\delta)$. This change of variable is strictly monotone, so $\{\xi:S(\xi)\leq\kappa\}$ is an interval containing $\xi_1$. Hence, $E$ is non-increasing on this interval and non-decreasing after it, so its maximum on $[\xi_1,\xi_\beta]$ is attained at an endpoint. Since $\xi_1<\xi_\alpha<\xi_\beta$, we obtain $E(\xi_\alpha)\leq0$. Taking the supremum over the binary input pairs proves $\etaJ_\alpha(W)\leq\etaJ_\beta(W)$.

Now let $\beta=\infty$ and $1<\alpha<\infty$. Set $\kappa=\etaJ_\infty(W)$ and retain the notation above for a binary input pair. By Lemma~\ref{lem:order-convex}, we have that
\[
 \lim_{\xi\to\infty}S(\xi)
 =\max_j e_j-\min_j e_j
 =\frac{\Jdiv{\infty}(Q_0,Q_1)}
        {\Jdiv{\infty}(P_0,P_1)}
 \leq\kappa.
\]
For PMFs $R_0,R_1$ with common support, let
\[
 d_{\mathrm{TV}}(R_0,R_1)=\frac12\sum_j|R_0(j)-R_1(j)|.
\]
Splitting the sum below according to the sign of $R_0(j)-R_1(j)$ and bounding the log-likelihood ratio by its extreme values gives
\begin{align*}
 \Jdiv{1}(R_0,R_1)
 &=\sum_j(R_0(j)-R_1(j))\log\frac{R_0(j)}{R_1(j)}\\
 &\leq d_{\mathrm{TV}}(R_0,R_1)\,\Jdiv{\infty}(R_0,R_1),
\end{align*}
with equality when $R_0,R_1$ are binary. Applying this inequality at the output, equality at the input, and the DPI for total variation gives
\[
 S(\xi_1)
 =\frac{\Jdiv{1}(Q_0,Q_1)}{\Jdiv{1}(P_0,P_1)}
 \leq\lim_{\xi\to\infty}S(\xi)
 \leq\kappa.
\]
By Lemma~\ref{lem:order-convex}, $S$ is convex in $\nu=1/(\xi+\delta)$ on $[0,1/(\xi_1+\delta)]$, including its continuous extension to $\nu=0$. Since $S$ is at most $\kappa$ at both endpoints, we have $S(\xi)\le\kappa$ for every $\xi\ge\xi_1$. Thus $E'\leq0$ and $E(\xi_1)=0$ imply $E(\xi_\alpha)\leq0$. Taking the supremum over binary input pairs proves $\etaJ_\alpha(W)\leq\etaJ_\infty(W)$ for
$\alpha>1$. For $0<\alpha\leq1$, the finite-order result gives $\etaJ_\alpha(W)\leq\etaJ_2(W)\leq\etaJ_\infty(W)$.
\end{proof}


\section{Symmetric Channels}\label{app:symmetric}

\subsection{Proof of Theorem~\ref{thm:symmetric}}
\begin{proof}
Fix two input symbols. We first compute the chi-squared coefficient and then establish the bounds at the remaining orders. Let
\[
 h=v+u=1-(q-2)u,\qquad r=\frac{|v-u|}{v+u}.
\]
Given either input, the output belongs to the chosen pair with probability $h$. Conditional on this event, the channel is a binary symmetric channel $B_r$ with crossover probability $(1-r)/2$, after exchanging the two output labels if $v<u$. Here, we have $0<h\leq1$ and $0<r<1$.

Each of the remaining $q-2$ output symbols has probability $u$ under both inputs. When $q>2$, we can merge these symbols into one erasure and recover their original labels by drawing uniformly among them after an erasure. Data processing in both directions then gives equality of the corresponding divergences. Thus, on the two chosen inputs, $W$ is equivalent to $B_r$ followed by an independent erasure with probability $1-h$. For $q=2$, we have $h=1$ and there is no erasure.

Let us write $\mu_z=((1+z)/2,(1-z)/2)$ for the binary PMF whose two probabilities differ by $z\in[-1,1]$. Then $\mu_zB_r=\mu_{rz}$. For $x\ne y$, $|x|\leq1$, $|y|<1$,
we have $\chi^2(\mu_x\|\mu_y)=(x-y)^2/(1-y^2)$. Since the erasure has equal probability under both inputs, the output chi-squared divergence is $h\,\chi^2(\mu_{rx}\|\mu_{ry})$. Dividing by the input divergence gives
\[
 hr^2\,\frac{1-y^2}{1-r^2y^2}.
\]
The maximum of this expression is $hr^2$, attained at $y=0$. The binary reduction for chi-squared divergence~\cite[Thm.~2]{ordentlich2022} therefore gives $\eta_{\chi^2}(W)=hr^2=(v-u)^2/(v+u)$.~\eqref{eq:local-ratio} gives $\etaJ_\rho(W)\geq hr^2$ at every finite order, with equality for $0<\rho\leq1$ by
Thm.~\ref{thm:binary}.

For the finite-order upper bound, we apply data processing to the independent
erasure. Since every two input symbols give the same channel up to relabeling, Thm.~\ref{thm:binary} gives
\[
 \etaJ_\rho(W)\leq\etaJ_\rho(B_r).
\]
For $1<\rho<\infty$, Lemma~\ref{lem:bsc} below gives $\etaJ_\rho(B_r)<r$. This proves the finite-order bounds in~\eqref{eq:qary-bounds}. At order infinity, Birkhoff's contraction formula~\cite{birkhoff1957} gives
\[
 \etaJ_\infty(W)=\tanh\!\left(\frac{\Delta(W)}4\right),
\]
where the projective diameter of this positive channel is
\[
 \begin{aligned}
 \Delta(W)
 &=\max_{x,x',y,y'}\log
   \frac{W(y|x)W(y'|x')}{W(y'|x)W(y|x')}\\
 &=2|\log(v/u)|.
 \end{aligned}
\]
Hence $\etaJ_\infty(W)=|v-u|/(v+u)=r$, as also obtained in~\cite[Thm.~4.3]{yadav2026}. This completes our proof of part~(a). If $q=2$, Lemma~3 also gives
$\eta^{\mathrm{J}}_\rho(W)=r^2=\eta_{\chi^2}(W)$ for $1<\rho\le\rho_\star$.

To establish strict inequality in the lower bound, we construct a pair whose ratio exceeds $hr^2$. Fix $\rho>1$ and consider $\mu_z,\mu_{-z}$ with $0<z<1$. These PMFs differ only by a permutation, so their two directional power sums are equal.
Let $s=2\rho-1$ and $a=\atanh z$. Then, $\mu_z=(e^a,e^{-a})/(2\cosh a)$. Substitution in~\eqref{eq:renyi} gives the logarithm of their common power sum,
\begin{equation}
 L_s(z)=\log\cosh(s\atanh z)-\log\cosh(\atanh z).
 \label{eq:q-logsum}
\end{equation}
At the output, the erasure contributes $1-h$ to each power sum. The two retained symbols contribute $h\exp L_s(rz)$. The SDPI ratio of this input pair is therefore
\begin{equation}
 \frac{\log(1-h+h\exp L_s(rz))}{L_s(z)}.
 \label{eq:q-test}
\end{equation}

As $z\to0$, both input PMFs approach the uniform PMF and the ratio tends to $hr^2$. To determine when this ratio is strictly larger for small $z>0$, let $K=s^2-1=4\rho(\rho-1)$. Expanding~\eqref{eq:q-logsum} at zero gives
\begin{equation}
 L_s(z)=\frac K2 z^2+\frac{K(2-K)}{12}z^4+O(z^6).
 \label{eq:q-taylor}
\end{equation}
Using $\log(1-h+h e^w)=hw+h(1-h)w^2/2+O(w^3)$ in~\eqref{eq:q-test}, we obtain $hr^2(1+\gamma_\rho z^2+O(z^4))$,
where
\[
 \gamma_\rho=\frac{(1-r^2)(K-2)}{6}
              +\frac{r^2(1-h)K}{4}.
\]
Substituting $1-r^2=4uv/h^2$ and $1-h=(q-2)u$ shows that
$\gamma_\rho>0$ exactly when
\[
 \rho(\rho-1)>\frac{4v}{8v+3(q-2)(v-u)^2},
\]
or, equivalently, $\rho>\rho_c(W)$. For any such order, choosing $z>0$ sufficiently small gives a ratio strictly larger than $hr^2$, proving part~(b). When $q=2$, we have $\rho_c(W)=\rho_\star$, and this proves strict inequality at every $\rho>\rho_\star$, completing part~(c).
\end{proof}

\subsection{The binary symmetric channel $(q=2)$}\label{app:bsc}
In this section, we prove Lemma~\ref{lem:bsc}, which we used in the proof of Thm.~\ref{thm:symmetric}. For the binary symmetric channel, it suffices to consider the input pairs $\mu_z,\mu_{-z}$.

\begin{lemma}\label{lem:bsc}
Let $B_r$ be the binary symmetric channel with crossover probability
$(1-r)/2$, where $0<r<1$. For $1<\rho<\infty$, let $s=2\rho-1$ and let $L_s$ be as in~\eqref{eq:q-logsum}. Then
\begin{equation}
 \etaJ_\rho(B_r)=\sup_{0<z<1}\frac{L_s(rz)}{L_s(z)}<r.
 \label{eq:bsc-ratio}
\end{equation}
Furthermore, $\etaJ_\rho(B_r)=r^2$ for $1<\rho\leq\rho_\star$.
\end{lemma}

\begin{proof}
Since $\rho>1$, both input PMFs have full support, so we can write them as $\mu_x,\mu_y$ with $-1<y<x<1$, after interchanging the two PMFs if necessary. Let $\theta_0=\mathrm{arctanh}\,x$, $\theta_1=\mathrm{arctanh}\,y$, and $T=\theta_0-\theta_1$. The difference between the two log odds is $2T$. We first show that, for fixed $T$, the SDPI ratio is maximized at $x=-y$.

Let $d=(x-y)/2$ be the total variation distance between the two
input PMFs. Writing $\mu_x=(e^{\theta_0},e^{-\theta_0})/(2\cosh \theta_0)$ and using the
corresponding expression for $\mu_y$, we obtain
\begin{align*}
 \exp\bigl((\rho-1)\Jdiv{\rho}(\mu_x,\mu_y)\bigr)
 &=\frac{\cosh(\theta_0+\theta_1)+\cosh(sT)}{\cosh(\theta_0+\theta_1)+\cosh T}\\
 &=1+d V_s(T),
\end{align*}
where $V_s(T)=(\cosh(sT)-\cosh T)/\sinh T$. To obtain the second
line, we used the identity
\[
 d=\frac{\sinh T}{\cosh(\theta_0+\theta_1)+\cosh T}\leq\tanh(T/2).
\]
At fixed $T>0$, $d$ is largest when $\theta_0+\theta_1=0$, in which case the
bound is attained. We will also use that $V_s$ is positive and increasing on $T>0$. Indeed, $V_s(T)=2\sinh((\rho-1)T)\sinh(\rho T)/\sinh T$. The first factor $\sinh((\rho-1)T)$ is positive and increasing, and $\sinh(\rho T)/\sinh T$ is increasing since its logarithmic derivative is $\rho\coth(\rho T)-\coth T>0$. The last inequality follows from the increase of $\tau\mapsto\tau\coth\tau$ for $\tau>0$.

Passing the two inputs through $B_r$ changes $d$ to $rd$ and $T$ to $T_r=\atanh(rx)-\atanh(ry)$. The subtraction formula for $\tanh$ gives
\[
 \coth T_r=r\coth T+\frac{1-r^2}{2rd},
\]
so $T_r$ increases with $d$ when $T$ is fixed. Also $T_r\leq rT$, since the derivative of $\theta_0\mapsto\atanh(r\tanh \theta_0)$ is at most $r$.
In terms of $T$ and $d$, the SDPI ratio is
\[
 \frac{\log(1+rd V_s(T_r))}{\log(1+d V_s(T))}.
\]
For fixed $0<\zeta_0\leq \zeta_1$, the quotient $\log(1+\zeta_0d)/\log(1+\zeta_1d)$ is non-decreasing in $d$. Indeed, it is the average of $(\zeta_0/\zeta_1)(1+\zeta_1t)/(1+\zeta_0t)$ over $0\leq t\leq d$ with weights $\zeta_1/(1+\zeta_1t)$, and the function being averaged is non-decreasing. Here $\zeta_1=V_s(T)$ is fixed, while $\zeta_0=rV_s(T_r)\le\zeta_1$, since $T_r\le T$ and $r<1$, and $\zeta_0$ increases with $d$. Increasing $\zeta_0$ can only increase the numerator. Therefore, the ratio is maximized at $d=\tanh(T/2)$, or equivalently $x=-y$. For that pair,~\eqref{eq:q-test} with $h=1$ gives the ratio $L_s(rx)/L_s(x)$.
Taking the supremum over $T>0$ proves the identity in~\eqref{eq:bsc-ratio}.

Next, we establish an upper bound on this supremum. Recall that $K=s^2-1$, and let $w(z)=s\tanh(s\,\mathrm{arctanh}\,z)-z$. Differentiating~\eqref{eq:q-logsum} gives
\begin{align*}
L_s'(z)&=\frac{w(z)}{1-z^2},\\
 L_s''(z)&=\frac{K-w(z)^2}{(1-z^2)^2}.
\end{align*}
For $0<z<1$, concavity of $\tanh$ on $[0,\infty)$ gives $\tanh(s\atanh z)\leq sz$. Also $\tanh(s\atanh z)\leq1$. Together with $s>1$, these bounds give $0<w(z)\le\min\{Kz,s-z\}$. Since the two linear bounds meet at $z=1/s$, their minimum is at most $K/s$, so
\begin{equation*}
  0<w(z)\le K/s<\sqrt{K}.
\end{equation*}
Hence, we have $L_s''>0$. Since $L_s(0)=0$, strict convexity gives $L_s(rz)/L_s(z)<r$ at every $0<z<1$. To obtain a strict bound on the supremum, we also need the two endpoint limits. By~\eqref{eq:q-taylor}, the ratio tends to $r^2$ as $z\to0$. As $z\to1^-$, $L_s(z)\to\infty$ while $L_s(rz)$ stays bounded, so the ratio tends to zero. The ratio therefore extends continuously to $[0,1]$ and its maximum is
strictly smaller than $r$.

Finally, suppose $1<\rho\leq\rho_\star$, or equivalently $0<K\leq2$. We have $L_s''=K/(1-z^2)^2-(L_s')^2$ and $0<L_s'\leq Kz/(1-z^2)$. Differentiating and using these bounds together with $0<L_s''\le K/(1-z^2)^2$ gives
\[
 L_s'''(z)=\frac{4Kz}{(1-z^2)^3}-2L_s'(z)L_s''(z)
 \ \geq\ \frac{2K(2-K)z}{(1-z^2)^3}\geq0 .
\]
Because $L_s(0)=L_s'(0)=0$, integrating twice yields $L_s(z)/z^2=\int_0^1(1-t)L_s''(tz)\,dt$. The integrand is non-decreasing in $z$, so $L_s(rz)/L_s(z)\leq r^2$ for every $0<z<1$. Letting $z\to0$ gives equality in the supremum.
\end{proof}

\end{document}